\documentclass[A4,times,preprint,sort&compress,12pt]{elsarticle}
\usepackage[active]{srcltx}
\usepackage{bbm,xcolor}
\usepackage{mathrsfs}
\usepackage{tipa}
\usepackage{amsthm}
\usepackage{amssymb}
\usepackage{stackrel}
\usepackage{amsmath,amscd}
\usepackage{geometry}
\usepackage{rotating}
\usepackage{lscape}
\usepackage{longtable}
\usepackage{booktabs}
\usepackage[active]{srcltx}
\usepackage[centerlast]{caption}
\usepackage{array}      
\usepackage{multirow}   
\newtheorem{dl}{Theorem}[section]

\newtheorem{yl}[dl]{Lemma}
\newtheorem{dy}[dl]{Definition}
\newtheorem{tl}[dl]{Corollary}
\newtheorem{lz}[dl]{Example}

\newtheorem{xinzhi}[dl]{Proposition}

\numberwithin{equation}{section}
\newproof{pot1}{Proof of Theorem \ref{zhuyaotlnewthree}}
\newproof{pot11}{Proof of Corollary \ref{zhuyaotl}}
\newproof{pot2}{Proof of Theorem  \ref{a-A-dl-gen}}
\newproof{pot3}{Proof of Corollary \ref{QQQ}}
\newproof{pot4}{Proof of Corollary \ref{LLL}}
\newproof{pot5}{Proof of Theorem \ref{finaldl-new}}
\newproof{pot6}{Proof of Theorem \ref{QQQ-gen}}
\newproof{pot7}{Proof of Theorem \ref{LLL-gen}}
\newcommand{\poq}[2]{(#1;q)_{#2}}

\def\qed{\hfill \rule{4pt}{7pt}}
\def\pf{\noindent {\it Proof.} }

\newcommand{\poqq}[2]{(#1;q^2)_{#2}}

\usepackage[colorlinks=true,linkcolor=green,filecolor=brown,citecolor=green]{hyperref}

\begin{document}

\begin{frontmatter}
\title{New  theta function identities\\ in view of certain system of linear equations}
\author{Qi Chen\fnref{fn21,fn1}}
\fntext[fn1]{E-mail address: qchen2025@stu.suda.edu.cn}
\author{Xinrong Ma\fnref{fn21,fn3}}
\fntext[fn3]{Corresponding author. E-mail address: xrma@suda.edu.cn}
\address[fn21]{Department of Mathematics, Soochow University, Suzhou 215006,~P.~R.~China}
\address[fn22]{School of Mathematical  Sciences, Zhejiang Normal University, Jinhua 321004,~P.~R.~China}
\author{Jin Wang\fnref{fn22,fn11}}
\fntext[fn11]{Corresponding author.  E-mail address: jinwang@zjnu.edu.cn}
\begin{abstract}
In this paper, we first establish a generalized Schr\"{o}ter formula for the  product of $n$ theta functions, from which we may construct a system of linear equations. As their applications, we investigate many theta identities for different index sums $\Delta(n)$ for  $2\leq n\leq 5$. Among those, a few generalizations of both Borweins' and Schultz's   bi-variable theta function identities and some new three-variable theta identities are explored in details.
\end{abstract}

\begin{keyword} Jacobi theta function, infinite series expansion, triple product identity, Schr\"{o}ter formula, product formula, power sum,  linear equations, inverse relation,  
  Borweins' cubic identity, Schultz's bi-variable theta identity

\vspace{15pt}
\end{keyword}

\end{frontmatter}
\thispagestyle{empty}
\vspace{20pt}
\parskip 7pt
\setcounter{section}{0}
\baselineskip 16pt
\section{Introduction}
Throughout this paper, we adopt the standard notation and terminology for $q$-series found in the book  \cite{gasper}  by Gasper and Rahman.  Especially, we shall use the following definition of the 
Jacobi theta function
\begin{align*}
\theta(z;q):=\poq{z,q/z,q}{\infty}
\end{align*}
for $z\neq 0$, wherein the $q$-shifted factorial of variable $z$ with  base $q$, $0<|q|<1$, is given by
\begin{align*}
(z;q)_\infty
:=\prod_{n=0}^{\infty}(1-zq^n)
\end{align*}
and the multi-parameter compact forms are
\begin{align*}
    (z_1,z_2,\cdots,z_n;q)_\infty&:=(z_1;q)_\infty (z_2;q)_\infty\cdots (z_n;q)_\infty,\\
    \theta(z_1,z_2,\cdots,z_n;q)&:=\theta(z_1;q)\theta(z_2;q)\cdots \theta(z_n;q).
\end{align*}

For completeness, we  recall some basic facts on the Jacobi theta function that will be  used later.

\begin{yl}[Jacobi's triple product identity:  \mbox{\cite[(II.28)]{gasper}}]\label{yl1}
For any integer $n$ and  base $q$, define
$$\tau_q(n):=(-1)^nq^{n(n-1)/2}.$$ Then
\begin{align*}
 \theta(z;q)=\sum_{n=-\infty}^\infty \tau_q(n)z^n.
 \end{align*}
\end{yl}

\begin{yl}[\mbox{\cite[p.7, Lem. 1.2.4]{berndt}}]\label{addedlemma} Jacobi theta function $\theta(z;q)$ satisfies 
\begin{align*}
\theta(z;q)=\theta(q/z;q)=\tau_q(n)z^n\theta(zq^n;q).
 \end{align*}
\end{yl}

Recall that  in the paper \cite{Ma-3}, the second author showed
\begin{yl}[Expansion for the product of two theta functions with  bases $p$ and $q$]\label{dlthree}For any integer  $ t\geq 0$, bases $p$ and $q$, and complex numbers $a$ and $b$  with
$ab\not=0$, we have the Laurent  series expansion:
\begin{align}
\theta(az;p)\theta(bz^t;q)
=\sum_{n=-\infty}^{\infty}\tau_p(n)(az)^n~ \theta\big((-1/a)^tbp^{t(t+1)/2-tn};p^{t^2}q\big).
\label{mainid}
\end{align}
\end{yl}
Here  some remarks on Lemma \ref{dlthree} are necessary.  As demonstrated  in \cite{xrma,Ma-3},  by this product formula, we extended many known results to general forms. It is also by this formula that we obtained several interesting results  concerning Ramanujan's circular summation, products of theta functions, and the essence of Blecksmith-Brillhart-Gerst generalization of the classical Schr\"{o}ter formula \cite{bbg}.  As  direct applications of Lemma \ref{dlthree},  we established some product formulas of theta functions for Ramanujan's circular summation,  among the most interesting results are an elementary proof, a generalization of  Chan and Liu's circular summation \cite{liuadd}, and an analogue of Borweins and Garvan's well-known cubic theta function identity \cite{borwein-new}. The more details and the references can be found in \cite{xrma,Ma-3}, we do not repeat here.

In the present paper, still by Lemma \ref{dlthree} we shall establish the so-called generalized Schr\"{o}ter formula more general than \cite[Thm. 4.5]{Ma-3}.

\begin{dl}[The generalized Schr\"{o}ter formula]\label{zhuyaotlnewthree} 
 For any  nonzero complex numbers $y_1,y_2,\cdots,y_n$, write  $\textbf{Y}_n$ for $(y_1,$ $y_2,\cdots,y_{n})\in \mathbb{C}^n,|\textbf{Y}_n|=y_1y_2\cdots y_{n}$ and $\textbf{Q}_n$ for $(q^{r_1}, q^{r_2},\cdots,q^{r_n})$. Then it holds
\begin{align}
 \prod_{i=1}^{n}\theta(-y_i;q^{r_i})
=\sum_{s=0}^{\Delta(n)-1}q^{-s/2}\Gamma(s;\mathbf{Y}_{n}|\textbf{Q}_n)\theta\bigg(-|\mathbf{Y}_{n}|q^{s}; q^{\Delta(n)}\bigg),\label{newtttt-gen-new}
\end{align}
where \begin{subequations}
     \begin{align}
\Gamma(s;\textbf{Y}_n | \textbf{Q}_n)&:=\sum_{{\color{black}\Pi(n,s)}}q^{\frac{1}{2}
\sum_{j=1}^{n}r_jk_j^2}
\prod_{j=1}^{n}y_j^{k_j}\label{newgamma-gen}
   \end{align}
and 
 \begin{align}
    \Pi(n,s):=\bigg\{(k_1,k_2,\cdots,k_n)\in\mathbb{Z}^n\bigg|\sum_{i=1}^n r_ik_j=s\bigg\},~~ \Delta(n):=\sum_{j=1}^{n}r_j. 
 \end{align}
 \end{subequations}
 \end{dl}
It is worth mentioning that  $\Gamma(s;\textbf{Y}_n | \textbf{Q}_n)$ is a kind of Riemann theta series which is important to Riemann surface. We refer the reader to \cite{Fay} for further details.  As direct applications of Theorem \ref{zhuyaotlnewthree}, we further set up a pair of inverse relations for theta functions.
 \begin{dl}\label{a-A-dl-gen} With the same notation as in Theorem \ref{zhuyaotlnewthree}. 
  Let $\omega=\exp(2\pi i/\Delta(n))$ be a primitive $\Delta(n)$-th root of unity.  Then for arbitrary integers $s: 0\leq s\leq \Delta(n)-1$, it holds
\begin{subequations}
     \begin{align}
        a_s=\sum_{i=0}^{\Delta(n)-1}\omega^{si}A(i),\label{a-A-gen} 
    \end{align}
    or equivalently,
     \begin{align}
\Delta(n) A(s)=\sum_{i=0}^{\Delta(n)-1}\omega^{-si}a_i,
\label{tttt-inverse-gen}
\end{align}   
\end{subequations}
    where we define
\begin{align}
a_s&=\prod_{i=1}^{n}\theta(-y_i\omega^{r_is};q^{r_i}),\quad\,A(s)=q^{-s/2}\Gamma(s;\textbf{Y}_n| \textbf{Q}_n)\theta\bigg(-|\textbf{Y}_n|q^{s}; q^{\Delta(n)}\bigg).\label{tttt-inverse-newdef-n}
\end{align}
  \end{dl}
More interestingly, from Theorem  \ref{a-A-dl-gen}, we can derive two general identities of  power-sum functions for theta functions.
 \begin{dl}\label{QQQ-gen} With the same notation as Theorem  \ref{a-A-dl-gen}.
 Then for any integers $m\geq 1,\Delta(n)\geq 1$, we have
 \begin{subequations}
 \begin{align}
\Delta(n)^{m-1}\sum_{i=0}^{\Delta(n)-1}A(i)^m&=\sum_{S(m,\Delta(n))}\binom{m}{i_0,i_1,\cdots,i_{\Delta(n)-1}}\prod_{k=0}^{\Delta(n)-1}a_k^{i_k},\label{dualform-gen}\\
\frac{1}{\Delta(n)}\sum_{i=0}^{\Delta(n)-1}a_i^m&=\sum_{S(m,\Delta(n))}\binom{m}{i_0,i_1,\cdots,i_{\Delta(n)-1}}\prod_{k=0}^{\Delta(n)-1}A(k)^{i_k}.
         \label{YYYYYY-new-gen}
     \end{align}
     \end{subequations}
where $\binom{m}{i_0,i_1,\cdots,i_{n-1}}$ denotes the usual multi-nominal coefficient and 
\begin{align}S(m,n):=\bigg\{(i_0,i_1,\cdots,i_{n-1})\big|\sum_{j=0}^{n-1}{i_j}=m \,\,\mbox{and}\, \sum_{j=0}^{n-1}{j i_j}\equiv0\pmod {\Delta(n)}\bigg\}\label{defi}.\end{align}
\end{dl}

As we shall exhibit later, more easy-to-use versions of Theorems \ref{zhuyaotlnewthree}-\ref{QQQ-gen}  are  the special cases $r_i=1$. In this case, we  suppress $\textbf{Q}_n$ for clarity.
\begin{tl}[\mbox{\cite[Thm. 4.5]{Ma-3}}]\label{zhuyaotl} With the same notation as in Theorem \ref{zhuyaotlnewthree}. We have 
\begin{align}
\prod_{i=1}^{n}\theta(-y_i;q)=
\sum_{s=0}^{n-1}q^{-s/2}
\Gamma(s;\textbf{Y}_n)\theta
\big(-|\textbf{Y}_n|q^{s};q^{n}\big),\label{tttt}
\end{align}
where \begin{align}
\Gamma(s;\textbf{Y}_n):=\sum_{i_1+i_2+\cdots+i_{n}=s}q^{\frac{1}{2}
\sum_{j=1}^{n}i_j^2}
\prod_{j=1}^{n}y_j^{i_j}.\label{gamma}
\end{align}
\end{tl}
  
\begin{tl}\label{a-A-dl} With the same notation as in Corollary  \ref{zhuyaotl}. Let $\omega$ be a primitive $n$-th root of unity.  Then for arbitrary integers $s: 0\leq s\leq n-1$, it holds
\begin{subequations}
     \begin{align}
        a_s&=\sum_{i=0}^{n-1}\omega^{si}A(i),\label{a-A}\\ 
n A(s)&=\sum_{i=0}^{n-1}\omega^{-si}a_i,
\label{tttt-inverse}
\end{align}   
\end{subequations}
    where we define
\begin{align}
a_s&=\prod_{j=1}^n\theta(-y_j\omega^{s};q),\quad\,A(s)=q^{-s/2}\Gamma(s;\textbf{Y}_n)\theta
\big(-|\textbf{Y}_n|q^{s};q^{n}\big).\label{tttt-inverse-newdef}
\end{align}
\end{tl}

As  special applications of the above theorem, we obtain the following  conclusions which will be  frequently used later.
 \begin{tl}\label{QQQ} With the same notation as above.
 Then for any integers $m,n\geq 1$, we have
 \begin{subequations}
 \begin{align}
n^{m-1}\sum_{i=0}^{n-1}A(i)^m&=\sum_{S(m,n)}\binom{m}{i_0,i_1,\cdots,i_{n-1}}\prod_{k=0}^{n-1}a_k^{i_k},\label{dualform}\\
         \frac{1}{n}\sum_{i=0}^{n-1}a_i^m&=\sum_{S(m,n)}\binom{m}{i_0,i_1,\cdots,i_{n-1}}\prod_{k=0}^{n-1}A(k)^{i_k}.
         \label{YYYYYY-new}
     \end{align}
\end{subequations}
 \end{tl}

As direct applications of Theorem \ref{QQQ-gen}  above, we can establish
\begin{dl}\label{finaldl-new} With the same notation as in Theorem \ref{QQQ-gen}. 
Assume further that   $\omega=\exp(2\pi i/3)$, the cubic root of unity. Then
\begin{align}
A(0)^3+A(1)^3+A(2)^3=3A(0)A(1)A(2)+a_0a_1a_2,\label{generalcubic-pecular}
\end{align}
where
\begin{subequations}
 \begin{align}
A(s)&=q^{-s/2}\Gamma(s;y_1,y_2,y_{3})\theta(-y_1y_2y_3q^s;q^3),\label{eq22}\\
a_s&=\prod_{j=1}^3\theta(-y_j\omega^{s};q),\quad s=0,1,2.\label{eq33}
\end{align}
\end{subequations}
\end{dl}
It is worth mentioning that Theorem \ref{finaldl-new} leads us not only to Borweins's cubic theta identity \cite[Thm. 3.20]{borweinadded} but also to a new characterization of the bi-variate analogue \cite[Cor. 4.3]{schu} by D. Schultz. The reader is referred to \cite{borwein,borwein-new,liuaddnew2022} for further details and to \cite{chapt,coo-added,hirsch,schu} for its various generalizations. Especially noteworthy is  in their latest paper \cite{liuaddnew}, S.H. Chan et al. reproved  Schultz-type identities in some different ways. 

Our paper is organized as follows. In the next section, we shall give all related proofs for the above theorems. Section \ref{sec3} is devoted to applications of these theorems to theta function identities, corresponding to different values of integers $n\leq 5$ and $\Delta(n)$.
\section{The proofs of the main theorems and  corollaries }\label{sec2}
 \subsection{A general expansion formula}
 Let us begin with the special case  of  (\ref{mainid}) by specifying  $t=1$.
 Then we obtain the following  general expansion formula.
\begin{yl}\label{aeqb}For arbitrary 
complex numbers $p,q: |p|,|q|<1$, it holds
\begin{align}
\theta(a;p)\theta(b;q)
=\sum_{n=-\infty}^{\infty}\tau_p(n)a^n~ \theta\bigg(-\frac{b}{a}p^{1-n};pq\bigg).
\label{mainid-tl4}
\end{align}
\end{yl}
As expected, with the help of Lemma \ref{aeqb}, we may readily establish the following expansion for the production of arbitrary $n$ theta functions. 
\begin{yl}\label{mthetadl0}
For any integer $n\geq 2$ and $q_i:|q_i|<1$, it holds
    \begin{align}
        \prod_{i=1}^{n}\theta(y_i;q_i)
    & =\sum_{i_2,\cdots,i_{n}=-\infty}^\infty \theta\bigg((-1)^{n-1}y_1\prod_{j=2}^{n}\frac{q_j^{1-i_j}}{y_j};\prod_{j=1}^{n}q_j\bigg)\prod_{j=2}^{n}\tau_{q_j}(i_j)y_j^{i_j}.\label{CHEN-I}
    \end{align}
\end{yl}
\pf We first proceed to show \eqref{CHEN-I} by induction on $n$. Clearly, for $n=2$,  by   Lemma \ref{aeqb}, it holds
\begin{align*}
\theta(y_2;q_2)\theta(y_1;q_1)=\sum_{i_2=-\infty}^\infty \tau_{q_2}(i_2)y_2^{i_2}\theta\bigg(-\frac{y_1}{y_2}q_2^{1-i_2};q_1q_2\bigg).
\end{align*}
Assume that \eqref{CHEN-I} holds for the integer $n-1$, i.e.,
\begin{align*}
    \prod_{i=1}^{n-1}\theta(y_i;q_i)=\sum_{i_2,\cdots,i_{n-1}=-\infty}^\infty \prod_{j=2}^{n-1}\tau_{q_j}(i_j)y_j^{i_j}\theta\bigg((-1)^{n-2}y_1\prod_{j=2}^{n-1}\frac{q_j^{1-i_j}}{y_j};\prod_{j=1}^{n-1}q_j\bigg).
\end{align*}
Now we turn to show \eqref{CHEN-I} also holds for $n$. To that end, by virtue of the inductive hypothesis, we have
\begin{align*}
\prod_{i=1}^{n}\theta(y_i;q_i)&=\theta(y_n;q_n)\sum_{i_2,\cdots,i_{n-1}=-\infty}^\infty \prod_{j=2}^{n-1}\tau_{q_j}(i_j)y_j^{i_j}\theta\bigg((-1)^{n-2}y_1\prod_{j=2}^{n-1}\frac{q_j^{1-i_j}}{y_j};\prod_{j=1}^{n-1}q_j\bigg)\\
    &=\sum_{i_2,\cdots,i_{n-1}=-\infty}^\infty \prod_{j=2}^{n-1}\tau_{q_j}(i_j)y_j^{i_j}\bigg\{\theta(y_n;q_n)\theta\bigg((-1)^{n-2}y_1\prod_{j=2}^{n-1}\frac{q_j^{1-i_j}}{y_j};\prod_{j=1}^{n-1}q_j\bigg)\bigg\}.
\end{align*}
At this stage, by applying Lemma \ref{aeqb} to the product of theta functions within the curly brackets, we have
\begin{align*}
     \prod_{i=1}^{n}\theta(y_i;q_i)&=\sum_{i_2,\cdots,i_{n-1}=-\infty}^\infty \prod_{j=2}^{n-1}\tau_{q_j}(i_j)y_j^{i_j}\\
     &\qquad \times\sum_{i_n=-\infty}^\infty\tau_{q_n}(i_n)y_n^{i_n}\theta\bigg(-\frac{(-1)^{n-2}y_1\prod_{j=2}^{n-1}\frac{q_j^{1-i_j}}{y_j}}{y_n}q_n^{1-i_n};\prod_{j=1}^{n}q_j\bigg)\\
     &=\sum_{i_2,\cdots,i_{n}=-\infty}^\infty \prod_{j=2}^{n}\tau_{q_j}(i_j)y_j^{i_j}\theta\bigg((-1)^{n-1}y_1\prod_{j=2}^{n}\frac{q_j^{1-i_j}}{y_j};\prod_{j=1}^{n}q_j\bigg).
\end{align*}
It asserts  \eqref{CHEN-I} is indeed true for $n$. Finally, by induction, we see that \eqref{CHEN-I} is true for all integers $n\geq 2$. The theorem is proved.
\qed

Evidently,  \eqref{CHEN-I}  is symmetric with respect to $y_1$ and $y_n$, which permits us to reformulate  it as the following easy-to-use form. We should point that \eqref{CHEN-II} was recorded as \cite[Thm. 3.6]{Ma-3} by Ma and Wei but without proof. 
\begin{dl}[{\rm \cite[Thm. 3.6]{Ma-3}}]\label{easytouse}For any integer $n\geq 2$ and $q_i:|q_i|<1$, it holds
    \begin{align}
        \prod_{i=1}^{n}\theta(y_i;q_i)
   =\sum_{i_1, i_2, \dots, i_{n-1} = -\infty}^{\infty} \theta\bigg((-1)^{n-1}y_n \prod_{j=1}^{n-1} \frac{q_j^{1-i_{j}}}{y_j}; \prod_{j=1}^{n} q_j\bigg) \prod_{j=1}^{n-1} \tau_{q_j}(i_j)y_j^{i_j}.\label{CHEN-II}
    \end{align}
\end{dl}

\subsection{Proof of the generalized Schr\"{o}ter formula}
By virtue of  Theorem  \ref{easytouse},   we are able to show  
Theorem   \ref{zhuyaotlnewthree} which states a finite-sum identity for the  product of any $n$ theta functions.
\begin{pot1}
  By putting $q_i=q^{r_i},r_i\in \mathbf{N}_{+}$ in \eqref{CHEN-II}, we have
    \begin{align*}
        \prod_{i=1}^{n}\theta(y_i;q^{r_i})
   &=\sum_{k_1, \dots, k_{n-1} = -\infty}^{\infty} \theta\bigg((-1)^{n-1}y_n \frac{q^{\sum_{j=1}^{n-1}r_j(1-k_{j})}}{\prod_{j=1}^{n-1}y_j}; q^{\Delta(n)}\bigg)  q^{\sum_{j=1}^{n-1}r_j\binom{k_j}{2}}\prod_{j=1}^{n-1}(-y_j)^{k_j}\\ 
   &=\sum_{k_1, \dots, k_{n-1} = -\infty}^{\infty}q^{\sum_{j=1}^{n-1}r_j\binom{k_j}{2}} \theta\bigg((-1)^{n-1}\frac{\prod_{j=1}^{n-1}y_j}{y_nq^{-r_n}} q^{\sum_{j=1}^{n-1}r_jk_{j}}; q^{\Delta(n)}\bigg) \prod_{j=1}^{n-1}(-y_j)^{k_j}.
   \end{align*}
   In what follows, we write $\mathbf{B}_n$ for $(-1)^n\prod_{j=1}^{n-1}y_jq^{r_n}/y_n$ and reformulate this expansion as the form
    \begin{align*}
        \prod_{i=1}^{n}\theta(y_i;q^{r_i})
     &=\sum_{k_1, k_2, \dots, k_{n-1} = -\infty}^{\infty}q^{\sum_{j=1}^{n-1}r_j\binom{k_j}{2}} \theta\bigg(-\mathbf{B}_nq^{\sum_{j=1}^{n-1}r_jk_{j}}; q^{\Delta(n)}\bigg) \prod_{j=1}^{n-1}(-y_j)^{k_j}\\
     &=\sum_{M= -\infty}^{\infty} \theta\bigg(-\mathbf{B}_nq^M; q^{\Delta(n)}\bigg)q^{-M/2}\sum_{\sum_{j=1}^{n-1}r_jk_{j}=M}q^{\sum_{j=1}^{n-1}r_jk_j^2/2} \prod_{j=1}^{n-1}(-y_j)^{k_j}\\
     &=\sum_{M= -\infty}^{\infty} \theta\bigg(-\mathbf{B}_nq^M; q^{\Delta(n)}\bigg)q^{-M/2}\Gamma(M;-\mathbf{Y}_{n-1}|\textbf{Q}_{n-1}).
     \end{align*}
   Next, divide the sum according as the residue classes module $\Delta(n-1)$, i.e., let $$M=k\Delta(n-1)+s, 0\leq s\leq \Delta(n-1)-1.$$ Thus we get
 \begin{align}
        \prod_{i=1}^{n}\theta(y_i;q^{r_i})
         =\sum_{s=0}^{\Delta(n-1)-1}&\sum_{k=-\infty}^{\infty} \theta\bigg(-\mathbf{B}_nq^{k\Delta(n-1)+s}; q^{\Delta(n)}\bigg)q^{-(k\Delta(n-1)+s)/2}\nonumber\\
         & \times\Gamma(k\Delta(n-1)+s;-\mathbf{Y}_{n-1}|\textbf{Q}_{n-1}).\label{goodhapy}
     \end{align}
To proceed, we can simplify
     \begin{align*}
         &\theta\bigg(-\mathbf{B}_nq^{k\Delta(n-1)+s}; q^{\Delta(n)}\bigg)q^{-(k\Delta(n-1)+s)/2}\\
        = &\theta\bigg(-\mathbf{B}_nq^{k\Delta(n)+s-kr_n}; q^{\Delta(n)}\bigg)q^{-(k\Delta(n-1)+s)/2}\\
        = &q^{(-k^2+k)\Delta(n)/2-k(s-kr_n)-k\Delta(n-1)/2-s/2}\mathbf{B}_n^{-k}\theta\bigg(-\mathbf{B}_nq^{s-kr_n}; q^{\Delta(n)}\bigg)\\
        =&q^{-k^2\Delta(n-1)/2-ks+(k^2+k)r_n/2-s/2}\mathbf{B}_n^{-k}\theta\bigg(-\mathbf{B}_nq^{s-kr_n}; q^{\Delta(n)}\bigg)
     \end{align*}
     and
     \begin{align*}
        \Gamma(k\Delta(n-1)+s;-\mathbf{Y}_{n-1}|\textbf{Q}_{n-1})
        &=\sum_{\sum_{j=1}^{n-1}r_jk_{j}=k\Delta(n-1)+s}q^{\sum_{j=1}^{n-1}r_jk_j^2/2} \prod_{j=1}^{n-1}
        (-y_j)^{k_j}\\
                &=\sum_{\sum_{j=1}^{n-1}r_jk_{j}=s}q^{\sum_{j=1}^{n-1}r_j(k_j+k)^2/2} \prod_{j=1}^{n-1}(-y_j)^{k_j+k}\\
&=\prod_{j=1}^{n-1} (-y_j)^{k}q^{k^2\Delta(n-1)/2+sk}\Gamma(s;-\mathbf{Y}_{n-1}|\textbf{Q}_{n-1}).
     \end{align*}   
Inserting these results into \eqref{goodhapy}, we obtain
     \begin{align*}
         \prod_{i=1}^{n}\theta(y_i;q^{r_i})
                 &=\sum_{s=0}^{\Delta(n-1)-1}q^{-s/2}\Gamma(s;-\mathbf{Y}_{n-1}|\textbf{Q}_{n-1})\\
         &\qquad \times\sum_{k=-\infty}^{\infty}q^{(k^2+k)r_n/2}\mathbf{B}_n^{-k}\prod_{j=1}^{n-1} (-y_j)^{k}\theta\bigg(-\mathbf{B}_nq^{s-kr_n}; q^{\Delta(n)}\bigg)\\
               &=\sum_{s=0}^{\Delta(n-1)-1}q^{-s/2}\Gamma(s;-\mathbf{Y}_{n-1}|\textbf{Q}_{n-1})\sum_{k=-\infty}^{\infty}\tau_{q^{r_n}}(k)y_n^{k}\theta\bigg(-\mathbf{B}_nq^{s-kr_n}; q^{\Delta(n)}\bigg).
     \end{align*}
Applying Lemma \ref{aeqb} to the inner series, we  get
 \begin{align*}
         \prod_{i=1}^{n}\theta(y_i;q^{r_i})
    =\theta(y_n;q^{r_n})\sum_{s=0}^{\Delta(n-1)-1}q^{-s/2}\Gamma(s;-\mathbf{Y}_{n-1}|\textbf{Q}_{n-1})\theta((-1)^nq^s|\mathbf{Y}_{n-1}|;q^{\Delta(n-1)}).
    \end{align*}
 Canceling the factor $\theta(y_n;q^{r_n})$ from both sides, we obtain at once
 \begin{align*}
       \prod_{i=1}^{n-1}\theta(y_i;q^{r_i})
        =\sum_{s=0}^{\Delta(n-1)-1}q^{-s/2}\Gamma(s;-\mathbf{Y}_{n-1}|\textbf{Q}_{n-1})\theta\bigg((-1)^n|\mathbf{Y}_{n-1}|q^{s}; q^{\Delta(n-1)}\bigg).
   \end{align*} 
  Replacing each $y_k$ with $-y_k$ and then $n$ with $n+1$ we obtain 
  \eqref{newtttt-gen-new}.   \qed

  It is of interest that \eqref{newtttt-gen-new} contains  the classical Schr\"{o}ter formula (cf.  \cite[p.111, Exer. 3]{borweinadded}) 
\begin{tl}[The classical Schr\"{o}ter formula]\label{schorder}  For any coprime integers $(r,s)=1$, it  holds
  \begin{align}
 \theta\left(-a ; q^{r}\right) \theta\left(-b; q^{s}\right)
&=\sum_{k=0}^{r+s-1}\tau_s(k)(-b)^{k}\theta(-abq^{sk}; q^{r+s})\label{newtttt-gen-3new}\\
&\quad\times\theta\big(-a^{-s}b^{r}q^{ r sk+r s (r+s)/2};q^{rs(r+s)}\big).\nonumber
\end{align}
\end{tl}
\pf It is the consequence of \eqref{newtttt-gen-new} specified with 
$$n=2,y_1=a,y_2=b,r_1=r,r_2=s.$$As such, we have 
\begin{align}
 \theta\left(-a ; q^{r}\right) \theta\left(-b; q^{s}\right)
=\sum_{k=0}^{r+s-1}q^{-k/2}\Gamma(k;\textbf{Y}_2|\textbf{Q}_2)\theta\big(-abq^{k}; q^{r+s}\big).\label{newtttt-gen-new-new}
\end{align}
By solving the Diophantine equation
\[rk_1+sk_2=k,(r,s)=1,\]
 we have $k_1=a_0+st,k_2=b_0-rt$, where $a_0,b_0$ are arbitrary such that $ra_0+sb_0=k.$ 
Thus 
\begin{align*}
\Gamma(k;\textbf{Y}_2|\textbf{Q}_2)&=\sum_{rk_1+sk_2=k}q^{\frac{1}{2}(rk_1^2+sk_2^2)}
a^{k_1}b^{k_2}\\
&=q^{(a_0^2 r+b_0^2 s)/2}a^{a_0}b^{b_0}\sum_{t=-\infty}^{\infty}q^{(a_0-b_0) r s t+r s (r+s) t^2/2}
\bigg(\frac{a^s}{b^{r}}\bigg)^{t}\\
&=q^{(a_0^2 r+b_0^2 s)/2}a^{a_0}b^{b_0}\theta\bigg(-q^{(a_0-b_0) r s+r s (r+s)/2}
\frac{a^s}{b^{r}};q^{rs(r+s)}\bigg)
   \end{align*}
   and
    \begin{align*}
      \theta(-abq^{k}; q^{r+s})&=\theta(-abq^{ra_0+sb_0}; q^{r+s})\\
           &=(ab)^{-a_0}q^{-sa_0(b_0-a_0)-(r+s)\binom{a_0}{2}}\theta(-abq^{s(b_0-a_0)}; q^{r+s}).
  \end{align*} 
Substituting these expressions into \eqref{newtttt-gen-new-new}, we get
\begin{align*}
 \theta\left(-a ; q^{r}\right) \theta\left(-b; q^{s}\right)
&=\sum_{\stackrel{ra_0+sb_0=k}{0\leq k\leq r+s-1}}\tau_{s}(b_0-a_0)(-b)^{b_0-a_0}\theta(-abq^{s(b_0-a_0)}; q^{r+s})
\\
&\qquad \qquad \times \theta\bigg(-a^{-s}b^{r}q^{(b_0-a_0) r s+r s (r+s)/2};q^{rs(r+s)}\bigg).
\end{align*}   
In what follows, we turn our attention to the index set of the summation.
 Denote $b_0-a_0$ by $d$. Since \[k=ra_0+sb_0=(r+s)a_0+s(b_0-a_0)=(r+s)a_0+sd,\]
    it is clear \[k\equiv sd \pmod {r+s}.\]
    Since $gcd(r,s)=1$, then $gcd(s,r+s)=1$, and the congruence equation $sd\equiv k \pmod {r+s}$ has a unique solution.
    Therefore, for any given $k\in\{0,1,\cdots,$ $r+s-1\}$, there exists a unique $d\in\{0,1,\cdots,r+s-1\}$ such that $k\equiv sd \pmod {r+s}$.
       Consequently, we see that \eqref{newtttt-gen-3new} holds.
    \qed
\end{pot1}


 From Corollary \ref{zhuyaotl} follows immediately
\begin{tl}[{\rm \cite[Thm. 3.5]{Ma-3}}]\label{ntheta} With the same notation as in Corollary  \ref{zhuyaotl}. Then for $n\geq 1$, we have
\begin{align*}
\theta^{n}(a;q)=\sum_{k=0}^{n-1}(-aq^{-1/2})^k
\Gamma_{n}(k)\theta((-1)^{n+1}a^{n}q^{k};q^{n}).
\end{align*}
where
\begin{align*}
\Gamma_n(k)=\sum_{i_1+i_2+\cdots+i_{n}=k}q^{\frac{1}{2}
   \big(i_1^2+i_2^2+\cdots+i_{n}^2\big)}.
 \end{align*}
\end{tl}
\pf It suffices to take $y_i=-a$ in Corollary  \ref{zhuyaotl} and verify that $\Gamma(k;\textbf{Y}_n)|_{y_i=a}=a^k\Gamma_n(k).$
 \qed

We point out here that the function $\Gamma_n(k)$ is closely related to Ramanujan's theta summations.  The reader may consult \cite[p. 54]{raman-s} and \cite[Eq. (9.1.1)]{andrewsberndt} for more details.
\subsection{Proofs of Theorems \ref{a-A-dl-gen} and \ref{QQQ-gen}}
Actually,  in view of  inverse relations, we may obtain a pair of theta identities equivalent to each other, i.e., Theorems \ref{a-A-dl-gen} and \ref{QQQ-gen}.
\begin{pot2}

 Define the parametric transformation
  \begin{align}
  \sigma_j: (y_1,y_2,\cdots,y_n)\to (y_1\omega^{r_1j},y_2\omega^{r_2j},\cdots,y_n\omega^{r_nj}).
  \end{align}
  Note that $\omega^{\Delta(n)}=1$. So it is easy to check
  \[\sigma_j(\Gamma(k;\textbf{Y}_n| \textbf{Q}_n))=\omega^{jk}\Gamma(k;\textbf{Y}_n| \textbf{Q}_n).\] 
 Applying $\sigma_j~ (0\leq j\leq \Delta(n)-1)$ successively to both sides of \eqref{newtttt-gen-new}, 
 we immediately obtain \eqref{a-A-gen}, i.e., the system of linear equations
\begin{align}
\begin{pmatrix}
    a_0,
    a_1,
    \cdots,
    a_{\Delta(n)-1}
\end{pmatrix}^T=\big(\omega^{ik}\big)_{0\leq i,k\leq \Delta(n)-1}\begin{pmatrix}
    A(0),
    A(1),
    \cdots,
    A({\Delta(n)-1})
\end{pmatrix}^T,\label{tttt-inverse-newnew-n}
\end{align}
where
\begin{align*}
    a_k&:=\prod_{i=1}^{n}\theta(-y_i\omega^{r_ik};q^{r_i}),\\
  A(j)&:=q^{-j/2}\Gamma(j;\textbf{Y}_n| \textbf{Q}_n)\theta\bigg(-|\textbf{Y}_n|q^{j}; q^{\Delta(n)}\bigg).
\end{align*}
Thanks to the matrix inversion (often called the discrete Fourier transform) \begin{align*}\big(\omega^{ij}\big)_{0\leq i,j\leq \Delta(n)-1}^{-1}=\frac{1}{\color{black}\Delta(n)}\big(\omega^{-ij}\big)_{0\leq i,j\leq \Delta(n)-1},
\end{align*}
we are able to solve \eqref{tttt-inverse-gen} from \eqref{tttt-inverse-newnew-n}. It completes the proof of the  theorem.
\qed
 \end{pot2}

From Theorem  \ref{a-A-dl-gen}, we can derive two general power-sum identities for theta functions, as stated by Theorem \ref{QQQ-gen}.

\begin{pot6}
To show \eqref{dualform-gen}, we compute directly via the use of multi-binomial theorem
\begin{align*}
\Delta(n)^{m}\sum_{k=0}^{\Delta(n)-1}A(k)^m=\sum_{\substack{i_0+\cdots+i_{\Delta(n)-1}=m}}\mu(i_0,\cdots,i_{\Delta(n)-1})\binom{m}{i_0,i_1,\cdots,i_{\Delta(n)-1}}\prod_{k=0}^{\Delta(n)-1}a_k^{i_k},
\end{align*}
where
$$\mu(i_0,\cdots,i_{\Delta(n)-1})=\sum_{k=0}^{\Delta(n)-1}\omega^{kX},\,  X=-\sum_{j=0}^{\Delta(n)-1}ji_j.$$
Then, it follows  quickly that
 \begin{align*}
   \mu(i_0,\cdots,i_{n-1}) &=\frac{\omega^{\Delta(n)X}-1}{\omega^X-1}=
   \left\{\begin{array}{ll}
        0,& \mbox{if}~~X\neq 0\pmod {\Delta(n)};\\
            \Delta(n),& \mbox{if}~~X= 0\pmod {\Delta(n)}.
        \end{array}\right.
 \end{align*}
  In other  words, 
   $\mu(i_0,\cdots,i_{\Delta(n)-1})=\Delta(n)$ if and only if  $\sum_{j=0}^{\Delta(n)-1}{j i_j}\equiv0\pmod {\Delta(n)}$. Hence, \eqref{dualform-gen} is confirmed.

 To show \eqref{YYYYYY-new-gen}, 
 we need only to compute by \eqref{a-A-gen} directly, resulting in
\begin{align}
\sum_{k=0}^{\Delta(n)-1}a_k^m=\sum_{i_0+i_1+\cdots+i_{\Delta(n)-1}=m}\lambda(i_0,\cdots,i_{\Delta(n)-1})\binom{m}{i_0,\cdots,i_{\Delta(n)-1}}\prod_{k=0}^{\Delta(n)-1}A(k)^{i_k},\label{chenqiresult-gen}
    \end{align}
where the coefficient $$\lambda(i_0,\cdots,i_{\Delta(n)-1})=\sum_{j=0}^{\Delta(n)-1}\omega^{jY},  Y=\sum_{j=0}^{\Delta(n)-1}{ji_j}.$$
  Clearly,
 it follows  that
 \begin{align*}
   \lambda(i_0,\cdots,i_{\Delta(n)-1})  &=\frac{\omega^{\Delta(n)Y}-1}{\omega^Y-1}=
   \left\{\begin{array}{ll}
        0,& \mbox{if}~~Y\neq 0\pmod {\Delta(n)};\\
             \Delta(n),& \mbox{if}~~Y= 0\pmod {\Delta(n)}.
        \end{array}\right.
 \end{align*}
 More precisely,
   $\lambda(i_0,\cdots,i_{\Delta(n)-1})=\Delta(n)$ if and only if  $\sum_{j=0}^{\Delta(n)-1}{ji_j}\equiv0\pmod {\Delta(n)}$. This simplifies \eqref{chenqiresult-gen} to the desired one.
\qed
\end{pot6}
\subsection{Two-line proof of Theorem \ref{finaldl-new}}
As mentioned earlier, Theorem \ref{finaldl-new} may serve as a common source  for Borweins's cubic theta identity \cite[Thm. 3.20]{borweinadded} and Schultz's  bivariate analogue \cite[Cor.4.3]{schu}.  The following is a very short proof for this theorem.
\begin{pot5}It suffices to take $\Delta(n)=3$ in Theorem \ref{QQQ-gen}. As a result, we get
    \begin{align*}
    9A(0)^3+9A(1)^3+9A(2)^3&=a_0^3+a_1^3+a_2^3+6a_0a_1a_2,\\
  a_0^3+a_1^3+a_2^3&=3A(0)^3+3A(1)^3+3A(2)^3+18A(0)A(1)A(2).
    \end{align*}
  That is
   \begin{align*}
9A(0)^3+9A(1)^3+9A(2)^3=3A(0)^3+3A(1)^3+3A(2)^3\\
+18A(0)A(1)A(2)+6a_0a_1a_2,
   \end{align*}       
which amounts to \eqref{generalcubic-pecular}.\qed
\end{pot5}
\section{Applications}\label{sec3}
In this part,we shall focus on applications  of the preceding theorems to theta  identities,  with an purpose  of  pursuing explicit theta identities. We shall  execute our discussions according to  the values of $n$ and $\Delta(n)$ for $2\leq n\leq 5$. As Table \ref{tableone} displays. 
\begin{landscape}
\begin{table}[p]
  \centering
  \resizebox{0.825\width}{0.725\height}{
 \renewcommand{\arraystretch}{0.65}
  \begin{tabular}{|c|c|c|c|}
    \hline
         Section&$\begin{aligned}
           & {(n,\Delta(n))}\\
            & (r_1,\cdots,r_n)
         \end{aligned}$  & Main identities& Basic relations among $a_s$ and $A(s)$ \\
    \hline   
    {\S\ref{2-2}}&$\begin{aligned}
        {(2,2)}\\
        (1,1)
    \end{aligned}$&$\begin{aligned}&4A(0)A(1)=a_0^2-a_1^2\\
   & 2(A(0)^2+A(1)^2)=a_0^2+a_1^2\\
    &A(0)^2-A(1)^2=a_0a_1
    \end{aligned}$ &$\begin{aligned} a_0=A(0)+A(1)\\ a_1=A(0)-A(1)\end{aligned}$\\
    \hline
   {\S\ref{2-3}}&$\begin{aligned}
        {(2,3)}\\
        (1,2)
    \end{aligned}$&{$\begin{aligned}
     &\\
       & A(0)^3+A(1)^3+A(2)^3\\&=3A(0)A(1)A(2)+a_0a_1a_2               
        \end{aligned}$}&$\begin{aligned}
    A(s)&=q^{-s/2}\Gamma(s;\textbf{Y}_2| \textbf{Q}_2)\theta(-y_1y_2q^s; q^{3})\\
        \ast&|Y_n|=-q^i:A(3-i)=0,i=1,2,3\end{aligned}$\\
    \cline{1-2}\cline{3-3}
    $\begin{aligned}
        \S\ref{3-3-1}\\\S\ref{3-3-2}\\\S\ref{3-3-3}
    \end{aligned}$&$\begin{aligned}
        &~~{(3,3)~~}\\&(1,1,1)
    \end{aligned}$&$\begin{aligned}
    &\\
                &a_0^3 + a_1^3 + a_2^3=3 (A(0)^3+A(1)^3)=3a_0a_1a_2,\\ 
             &a_0^4 + a_1^4 + a_2^4=3 A(0)^4+ 12A(0)A(1)^3\\
    \end{aligned}$&$\begin{aligned}
    A(s)&=q^{-s/2}\Gamma(s;\textbf{Y}_3| \textbf{Q}_3)\theta(-y_1y_2y_3q^s; q^{3})\end{aligned}$\\ 
        \hline
       {\S\ref{3-4}}&$\begin{aligned}
           ~~~{(3,4)~~}\\ (1,1,2)
       \end{aligned}$&\multirow{-3}{*}{$\begin{aligned}
       &a_0=A(0)+A(1)+A(2),\\
       &a_0+a_2=2A(0)+2A(2),\\
       &a_1+a_3=2A(0)-2A(2),\\
       &\\
       &a_0-a_2=2A(1),\\
       &a_1-a_3=2\omega A(1)\end{aligned}
       \quad 
       \begin{aligned}
       &2A(0)^2+2A(2)^2=a_0a_2+a_1a_3\\
       &A(0)^4+A(1)^4+A(2)^4\\
       &\;-2\left(A(0)A(2)-A(1)^2\right)^2=a_0a_1a_2a_3\\
        &\qquad\qquad\qquad\quad\ast |Y_n|=-q\end{aligned}$} &$\begin{aligned}&\\&\\
    a_0&=A(0)+A(1)+A(2)\\
    a_1&=A(0)+\omega A(1)-A(2)\\
    a_2&=A(0)- A(1)+A(2)\\
    a_3&=A(0)-\omega A(1)-A(2)
       \end{aligned}$\\ 
  \cline{1-2}
   {\S\ref{delta4}}&$\begin{aligned}
      & {(4,4)~~}\\(1,&1,1,1)
   \end{aligned}$&&\\
    \hline
      {\S\ref{delta5}}&  $\begin{aligned}
        & {(5,5)~~}\\ (1,&1,1,1,1)
     \end{aligned}$&$\begin{aligned}
      12\sum_{k=0}^3A(k)^5&=G(a_0,a_1,a_2,a_3,a_4)\\
      &+5G(A(0), A(1), A(2),A(3),0),\\
12\sum_{k=0}^4a_k^5&=5G(a_0,a_1,a_2,a_3,a_4)\\
&+5^4G(A(0), A(1), A(2),A(3),0),\\
        &\ast G(x,y,x,u,v)\quad\mbox{is known}\end{aligned}$&$\begin{aligned}
      5^{m-1}\sum_{k=0}^3A(k)^m=\sum_{S(m,5)}\binom{m}{i_0,i_1,i_2,i_3,i_{4}}a_0^{i_0}a_1^{i_1}a_2^{i_2}a_3^{i_3}a_{4}^{i_{4}}\\
   \sum_{k=0}^4a_k^m=5\sum_{S(m,5)}
                \binom{m}{i_0,i_1,i_2,i_3,0}A(0)^{i_0}A(1)^{i_1}A(2)^{i_2}A(3)^{i_3}
          \end{aligned}$  \\
    \hline
    \end{tabular}
    }\caption{Outline for Section 3: Applications}\label{tableone}
\end{table}
\end{landscape} 
\subsection{Theta identities for the case $\Delta(2)$}\label{delta2}
\subsubsection{$\Delta(2)=2$: theta identities}\label{2-2}
\begin{dl}[Generalization of Jacobi's theta identity]
\begin{align}
\theta^2(-x,-y ; q)-\theta^2(x,y ; q)=4y\frac{(q^2;q^2)_\infty^4}{(q;q)_\infty^2}~ \theta\left(-x y,-x / y ; q\right).\label{id3.3}
\end{align}
\end{dl}
\pf It is the direct consequence of Corollary  \ref{a-A-dl}  with $n=2$ and $\omega=-1$. Actually, from \eqref{a-A} it follows that $a_0=A(0)+A(1)$ and $a_1=A(0)-A(1)$, giving
\begin{align}
    4A(0)A(1)=a_0^2-a_1^2.\label{simple}
\end{align}
In this case, we easily find  by making use of Jacobi's triple product identity (cf. Lemma \ref{yl1})
\begin{align*}
a_0 =\theta(-x,-y ; q),~~ &a_1=\theta(x,y; q)\qquad\mbox{and} \\
A(0) =\theta\left(-x y,-x q / y ; q^2\right),~~ &A(1)=y \theta\left(-x y q,-x / y ; q^2\right).
\end{align*}
Simplifying \eqref{simple} by the basic relation that 
$$\theta(x;q^2)\theta(xq;q^2)=\frac{(q^2;q^2)_\infty^2}{(q;q)_\infty}\theta(x;q)$$ yields what we wanted.
\qed

We remark \eqref{id3.3} can also be  proved by \cite[Entry 29 (i)/(ii)]{adithree}. The reason why   \eqref{id3.3} is referred as a generalization of Jacobi's theta identity is from which we can rediscover  Jacobi's theta identity.
\begin{tl}[{\rm Cf. \cite[Thm. 1.2]{liuaddnew}}]
\begin{align}
\theta^2\left(x q, y q; q^2\right)-\theta^2\left(-x q,-y q; q^2\right)&=x y q\left(\theta^2(xq^2, yq^2;q^2)-\theta^2(-xq^2, -yq^2;q^2)\right)\label{id3.33}
.
\end{align}
\end{tl}
\pf To show this, we only need to take in \eqref{id3.3} first
$
(q,x,y) \to (q^2, -x q ,-y q) $
to reduce \eqref{id3.3} to
\begin{align*}
\theta^2\left(x q, y q; q^2\right)-\theta^2\left(-x q,-y q; q^2\right)=-4 y q\frac{(q^4;q^4)_\infty^4}{(q^2;q^2)_\infty^2}\theta\left(-x y q^2,-x / y ; q^2\right).
\end{align*}
Next, set
$
(q,x,y) \to (q^2, -x q^2 ,-y q^2)$, 
 obtaining
\begin{align*}
\theta^2\left(x q^2,y q^2;q^2\right)-\theta^2\left(-x q^2,-y q^2; q^2\right)=-4yq^2\frac{(q^4;q^4)_\infty^4}{(q^2;q^2)_\infty^2}  \theta\left(-x y q^4,-x / y;q^2\right).
\end{align*}
Note that $\theta\left(-x y q^4; q^2\right)=\theta\left(-x y q^2; q^2\right)/(xyq^2)$. A comparison of both relations gives \eqref{id3.33}.
\qed

Continuing to use the algebraic relations $a_0=A(0)+A(1)$ and $a_1=A(0)-A(1)$, it is easy to establish
\begin{tl}
    \begin{align}
    & \theta^2(-x,-y ; q)+\theta^2(x,y ; q)=2(\theta^2(-xq/y,-xy ; q^2)+y^2\theta^2(-x/y,-xyq ; q^2))\label{togeeq1}.   \end{align}
\end{tl}
\pf Actually, \eqref{togeeq1} comes from $2(A(0)^2+A(1)^2)=a_0^2+a_1^2$.\qed

\begin{tl}
    \begin{align}
    \theta^2(-xq/y,-xy ; q^2)&-y^2\theta^2(-x/y,-xyq ; q^2)\nonumber
   \\ & =\frac{\poq{q}{\infty}^4}{(q^2;q^2)_{\infty}^2}\theta(x^2,y^2 ; q^2)\label{togeeq3}\\
    &=\theta^2(xq/y,xy ; q^2)-y^2\theta^2(x/y,xyq ; q^2)\label{togeeq2}.
    \end{align}
\end{tl}
\pf   \eqref{togeeq3} is  based on $A(0)^2-A(1)^2=a_0a_1$. By making the replacement $x\to -x$ in \eqref{togeeq3} and noting the right-hand side  remains unchanged,  so there follows \eqref{togeeq2}.
\qed
\begin{tl}
     \begin{align}
                 \theta^2\left(xq/y,xy;q^2\right)&-\theta^2\left(-xq/y,-xy; q^2\right)\nonumber\\
                 &=-xy\frac{(q^4;q^4)_\infty^4}{(q^2;q^2)_\infty^2}  \theta\left(-x^2q,-y^2q;q^2\right)\label{togeeq2-111}\\
                 &=y^2\left(\theta^2\left(x/y  ,xyq; q^2\right)-\theta^2\left(-x/y  ,-xyq; q^2\right)\right).\label{togeeq2-222}
             \end{align}
\end{tl}
\begin{proof}
             To show \eqref{togeeq2-111}, we only need to take in \eqref{id3.3}
             $(q,x,y) \to (q^2, -xq/y  ,-xy)$ and $(q,x,y) \to (q^2, -x/y  ,-xyq) $, respectively, obtaining
             \begin{align*}
             \theta^2\left(xq/y,xy;q^2\right)-\theta^2\left(-xq/y,-xy; q^2\right)=-4xy\frac{(q^4;q^4)_\infty^4}{(q^2;q^2)_\infty^2}  \theta\left(-x^2q,-y^2q;q^2\right)
             \end{align*}
             and
             \begin{align*}
             \theta^2\left(x/y  ,xyq; q^2\right)-\theta^2\left(-x/y  ,-xyq; q^2\right)=-4x/y \frac{(q^4;q^4)_\infty^4}{(q^2;q^2)_\infty^2}\theta\left(-x^2q,-y^2q ; q^2\right).
             \end{align*}
            A comparison of both relations gives \eqref{togeeq2-222}.
         \end{proof}
\subsubsection{$\Delta(2)=3$: theta identities}\label{2-3}
Suppose now that
 $r_1=1,r_2=2, \omega^3=1$ in Theorem \ref{a-A-dl-gen}. In this situation, it is clear that
\begin{align}
\begin{cases}
a_0=\theta(-y_1;q)\theta(-y_2;q^2),\\
a_1=\theta(-y_1\omega;q)\theta(-y_2\omega^{2};q^2),\\
a_2=\theta(-y_1\omega^2;q)\theta(-y_2\omega^4;q^2)
\end{cases}
~~\mbox{and}~~\label{n-2-12-A}
\begin{cases}
A(0)=\theta({\color{black}{-}}y_2q^3/y_1^2;q^6)\theta(-y_1y_2; q^{3})\\
    A(1)=y_1\theta({\color{black}{-}}y_2q/y_1^2;q^6)\theta(-y_1y_2q; q^{3})\\
    A(2)=y_1^2q\theta({\color{black}{-}}y_2q^{-1}/y_1^2;q^6)\theta(-y_1y_2q^2; q^{3}).
\end{cases}
\end{align}
Based on these, it is easily proved that
 \begin{dl}\label{JJJJJJ}
    \begin{align}
        \sum_{k=0}^2&y_1^{3k}q^{3\binom{k}{2}}\theta^3({\color{black}{-}}y_2q^{3-2k}/y_1^2;q^6)\theta^3(-y_1y_2q^k;q^3)\nonumber\\
        &=\frac{(q;q)_{\infty}^3(q^2;q^2)_{\infty}^3}{(q^3;q^3)_{\infty}(q^6;q^6)_{\infty}}\theta(-y_1^3;q^3)\theta(-y_2^3;q^6) \label{n-2-m-3A}\\&+3y_1y_2\frac{(q^3;q^3)_{\infty}^3(q^6;q^6)_{\infty}^3}{(q;q)_{\infty}(q^2;q^2)_{\infty}}\theta(-y_1y_2;q)\theta(-y_2q/y_1^2;q^2).\nonumber     
    \end{align}
     \end{dl}
\pf 
By  substituting the expressions of $A(s)$ given by \eqref{n-2-12-A} into Theorem \ref{finaldl-new} and simplifying with the relations
\begin{align*}
    \theta(x,xq,xq^2;q^3)&=\frac{(q^3;q^3)_{\infty}^3}{(q;q)_{\infty}}\theta(x;q),\\
    \theta(xq^{-1},xq,xq^3;q^6)&=-xq^{-1}\frac{(q^6;q^6)_{\infty}^3}{(q^2;q^2)_{\infty}}\theta(xq;q^2),
\end{align*}
 we obtain  \eqref{n-2-m-3A}.
\qed

With Theorem \ref{JJJJJJ} in hand, we now consider the special case $A(i)=0$ of \eqref{n-2-m-3A}, with a motivation to  finding more explicit theta identities. 

First of all, take $y_1y_2=-q$, i.e., $A(2)=0$. Then \eqref{n-2-m-3A} reduces to
\begin{tl}
 \begin{align}
        \theta^3(xq^2;q^6)+
    x\theta^3(xq^4;q^6)&=\frac{\poqq{q^2}{\infty}^3}{(q^3;q^3)_{\infty}(q^6;q^6)_{\infty}}\theta(-x;q^3)\theta(xq^3;q^6),\label{n=2-1}\\
     \theta^3(xq;q^3)+
    x\theta^3(xq^2;q^3)&=\frac{\poq{q}{\infty}^3}{(q^3;q^3)_{\infty}(q^6;q^6)_{\infty}}\theta(-x;q^3)\theta(x^2q^3;q^6).\label{n=2-1-111}
    \end{align}
\end{tl}
 \pf In this case, it is easy to compute that $A(2)=0$ and
     \begin{align*}A(0)=\theta(y_1^3q^2;q^6)\poq{q}{\infty},\quad    A(1)=y_1\theta(y_1^3q^4;q^6)\poq{q}{\infty}.
\end{align*}
After replacing $y_1^3$ with $x$, we get \eqref{n=2-1}. Note that \eqref{n=2-1-111} is a refined form of \eqref{n=2-1} after manipulation as Theorem \ref{JJJJJJ} and replacement of $q$ with $q^{1/2}$.
\qed

Next, let $y_1y_2=-q^2$ such that $A(1)=0$. Then \eqref{n-2-m-3A} becomes
\begin{tl}
    \begin{align}\label{n=2-2}
      \theta^3(xq;q^6)-x^2\theta^3(xq^5;q^6)=\frac{\poqq{q^2}{\infty}^3}{(q^3;q^3)_{\infty}(q^6;q^6)_{\infty}}\theta(-x;q^3)\theta(x;q^6).
    \end{align}
\end{tl}
\pf As such, we have 
\begin{align*}
    A(0)=\theta(y_1^3q;q^6)\poq{q}{\infty},~~
    A(2)=-y_1^2\theta(y_1^3q^5;q^6)\poq{q}{\infty}.
\end{align*}
After replacing $y_1^3$ with $x$, we get \eqref{n=2-2}.
\qed

We remark that when $y_1y_2=-q^3$, $A(0)=0$, \eqref{n-2-m-3A} leads us to \eqref{n=2-1} again. 
 Upon dividing \eqref{n=2-1} by \eqref{n=2-2} to cancel $\theta(-x;q^3)$ of both sides, it follows
\begin{tl} 
\begin{align}
    \theta(x;q^6)(\theta^3(xq^2;q^6)&+
    x\theta^3(xq^4;q^6))\\
    &=\theta(xq^3;q^6)(\theta^3(xq;q^6)-x^2\theta^3(xq^5;q^6)).\nonumber
\end{align}
\end{tl}


\subsection{Theta identities for the case $\Delta(3)$}\label{delta3}
\subsubsection{$\Delta(3)=3$: a short derivation for Borweins's cubic theta identity}\label{3-3-1}
Let us begin with  the following well-known cubic theta function identity discovered by J.M. and P.B. Borweins \cite{borwein}. 
\begin{tl}[{\rm Cf. \cite[Thm. 3.20]{borweinadded}}]
\begin{equation}
\mathfrak{a}^3(q)=\mathfrak{b}^3(q)+\mathfrak{c}^3(q),\label{hhhhhh}
  \end{equation}
  where  $\mathfrak{a}(q)$ is 
Ramanujan's well-known cubic theta function  given  by
\begin{align*}
\mathfrak{a}(q)=\sum_{i,j=-\infty}^{\infty}q^{i^2+ij+j^2}, \mathfrak{b}(q)=
\frac{\poq{q}{\infty}^3}{(q^3;q^3)_{\infty}}
\end{align*} and 
 $\mathfrak{c}(q)$ denotes  Borweins's cubic theta function (cf. \cite{borwein} or \cite[(1.8)]{borwein-new}):
\begin{align*}
\mathfrak{c}(q)=q^{1/3}\sum_{i,j=-\infty}^{\infty}q^{i^2+ij+j^2+i+j}
=3q^{1/3}\frac{(q^3;q^3)_{\infty}^3}{(q;q)_{\infty}}.
\end{align*}
  \end{tl}
  \pf To obtain \eqref{hhhhhh}, we take $y_1=y_2=y_3=- q^{1/3}$ in Theorem \ref{finaldl-new}, finding $$A(0)=\poq{q}{\infty}\mathfrak{a}(q),\, A(1)=\omega\poq{q}{\infty}\mathfrak{c}(q), A(2)=0$$
and $$a_0a_1a_2=
\frac{\poq{q}{\infty}^{12}}{(q^3;q^3)^3_{\infty}}=\poq{q}{\infty}^3
\mathfrak{b}^3(q).
$$
All these together specialize \eqref{hhhhhh} to one as we wanted. \qed
\subsubsection{$\Delta(3)=3$: a short derivation for Hirschhorn-Garvan-Borweins's  identity}\label{3-3-2}
As a direct application of Theorem \ref{finaldl-new}, we can recover the following Hirschhorn-Garvan-Borweins's one-variable theta identity. 
 \begin{tl}[{\rm Cf. \cite[(1.25)]{hirsch}}]\label{Hirschhorn-Garvan} 
\begin{align}
   a(z; q)^3=\mathfrak{b}^2(q) b\left(z^3;q\right)+c(z; q)^3,
\end{align}
 where
\begin{align*}
 a(z ; q)&=\sum_{i_1,i_2=-\infty}^{\infty} q^{i_1^2+i_1 i_2+i_2^2} z^{i_1-i_2}, \\
 b(z ; q)&=\sum_{i_1,i_2=-\infty}^{\infty} q^{i_1^2+i_1 i_2+i_2^2} \omega^{i_1-i_2} z^{i_2},\\
c(z ; q)&=\sum_{i_1,i_2=-\infty}^{\infty} q^{i_1^2+i_1 i_2+i_2^2+i_1+i_2+\frac{1}{3}} z^{i_1-i_2} .
\end{align*}
 \end{tl}
 \pf It follows from \eqref{generalcubic-pecular} by taking
 \[ y_1=-q^{1/3}z, y_2=-q^{1/3}/z, y_3=-q^{1/3}\]
such that $y_1y_2y_3=-q$.
In this case, we easily compute that
 \begin{align*}
A(0)&=\poq{q}{\infty}a(z;q), A(1)=-q^{-1/3}\poq{q}{\infty}c(z ; q),
\end{align*}
and
\begin{align*}
a_0a_1a_2&=\theta(-y_1^3,-y_2^3,-y_3^3;q^3)\\
&=\theta(qz^3,q^2z^3;q^3)\frac{\poq{q}{\infty}^{10}}{(q^3;q^3)^3}=\frac{\theta(z^3;q)}{\theta(z^3;q^3)}\poq{q}{\infty}^{9}.
\end{align*}
Note that from \cite[(1.22)]{hirsch}, it is clear that $a_0a_1a_2=\mathfrak{b}^2(q)b(z^3;q)$. 
\qed
\subsubsection{$\Delta(3)=3$: a generalizations of Borweins's cubic theta identity}\label{3-3-3}
Actually, as far as cubic theta functions are concerned, we may easily  derive from Corollary  \ref{a-A-dl} another general identity, i.e., Theorem \ref{finaldl}, analogous to the work of J.M. and P.B. Borweins, and F.G. Garvan \cite{borwein-new}. By contrast, our method does not involve  the theory of modular group.

For this purpose, we need to introduce the following six theta functions.
\begin{dy} For any $\mathbf{Z}=(z_1,z_2)\in \mathbb{C}^2\backslash(0,0)$ and $\omega=\exp(2\pi i/3)$, we  define
{\allowdisplaybreaks\begin{align*}
    \Theta_{1}(z_1,z_2)&:=\sum_{i_1,i_2=-\infty}^\infty \omega^{i_1-i_2}q^{(i_1+\frac{1}{3})^2+(i_2+\frac{1}{3})^2+(i_1+\frac{1}{3})(i_2+\frac{1}{3})}z_1^{i_1+\frac{1}{3}}z_2^{i_2+\frac{1}{3}},\\
    \Theta_{2}(z_1,z_2)&:=\sum_{i_1,i_2=-\infty}^\infty q^{(i_1+\frac{1}{3})^2+(i_2+\frac{1}{3})^2+(i_1+\frac{1}{3})(i_2+\frac{1}{3})}z_1^{i_1+\frac{1}{3}}z_2^{i_2+\frac{1}{3}},\\
     \Theta_{3}(z_1,z_2)&:=\sum_{i_1,i_2=-\infty}^\infty q^{i_1^2+i_2^2+i_1i_2}z_1^{i_1}z_2^{i_2},\\
    \Theta_{4}(z_1,z_2)&:=\sum_{i_1,i_2=-\infty}^\infty \omega^{i_1-i_2}q^{i_1^2+i_2^2+i_1i_2}z_1^{i_1}z_2^{i_2},\\
    \Theta_{5}(z_1,z_2)&:=\sum_{i_1,i_2=-\infty}^\infty q^{(i_1+\frac{2}{3})^2+(i_2+\frac{2}{3})^2+(i_1+\frac{2}{3})(i_2+\frac{2}{3})}z_1^{i_1+\frac{2}{3}}z_2^{i_2+\frac{2}{3}},\\
    \Theta_{6}(z_1,z_2)&:=\sum_{i_1,i_2=-\infty}^\infty \omega^{i_1-i_2}q^{(i_1+\frac{2}{3})^2+(i_2+\frac{2}{3})^2+(i_1+\frac{2}{3})(i_2+\frac{2}{3})}z_1^{i_1+\frac{2}{3}}z_2^{i_2+\frac{2}{3}}.
\end{align*}}
\end{dy}
We also need the special case that $r_1=r_2=r_3=1, \omega^3=1$ of Theorem \ref{a-A-dl-gen}. In terms of the above notation, $a_s$ and $A(s)$ take the form
\begin{align}
\begin{cases}
a_0=\theta(-y_1,-y_2,-y_3;q)\\
a_1=\theta(-y_1\omega,-y_2\omega,-y_3\omega;q)\\
a_2=\theta(-y_1\omega^2,-y_2\omega^2,-y_3\omega^2;q)
\end{cases}
\label{3-3-A}
  \end{align}
 and 
  \begin{align}  \begin{cases}
A(0)=\theta(-|Y_3|; q^3)\Theta_{3}(y_3/y_1,y_3/y_2)\\
A(1)=|Y_3|^{1/3}q^{-1/3}\theta(-|Y_3|q; q^3)\Theta_{2}(y_3/y_1,y_3/y_2)\\
A(2)=|Y_3|^{2/3}q^{-1/3}\theta(-|Y_3|q^{2}; q^3)\Theta_{5}(y_3/y_1,y_3/y_2).
\end{cases}
\end{align}
In the following, we will make use of some special cases of Theorem \ref{finaldl-new} to establish several bi-variable cubic theta identities analogue to Schultz's identity.
\begin{tl}\label{finaldl} For $\omega=\exp(2\pi i/3)$, we have
 \begin{align}
    \Theta_{3}^3(z_1,z_2)&-\Theta_{2}^3(z_1,z_2)=\Theta_{4}^3(z_1,z_2)-\Theta_{1}^3(z_1,z_2)\label{chenqi-new}\\
    &=\frac{(q;q)^6_\infty}{(q^3;q^3)^3_\infty}\theta(qz_1/z_2^2,qz_2/z_1^2,qz_1z_2;q^3).\label{chenqi-new2}
\end{align}
\end{tl}
\pf Assume that $|Y_3|=-q$, then $A(2)=0$ in Theorem \ref{finaldl-new} and substitute \eqref{3-3-A} into it gives rise to
\begin{align*}
    \Theta_{3}^3(y_3/y_1,y_3/y_2)-\Theta_{2}^3(y_3/y_1,y_3/y_2)=\frac{\poq{q}{\infty}^6}{(q^3;q^3)_{\infty}^3}\theta(-y_1^3,-y_2^3,-y_3^3;q^3).
\end{align*}
We now  apply the following two replacements 
\begin{align*}
    \sigma&:(y_1,y_2,y_3)\to(y_3/z_1,y_3/z_2,y_3),\\
    \tau&:(y_1,y_2,y_3)\to(y_3/z_1, y_3\omega^2/z_2,y_3\omega)
\end{align*}
to the above identity. 
In both cases, when $y_3^3=-qz_1z_2$, it is easy to check
\begin{align*}
    \Theta_{3}^3(z_1,z_2)-\Theta_{2}^3(z_1,z_2)=\frac{\poq{q}{\infty}^6}{(q^3;q^3)_{\infty}^3}\theta(qz_2/z_1^2,qz_1/z_2^2,qz_1z_2;q^3),
    \intertext{and}
    \Theta_{4}^3(z_1,z_2)-\Theta_{1}^3(z_1,z_2)=\frac{\poq{q}{\infty}^6}{(q^3;q^3)_{\infty}^3}\theta(qz_2/z_1^2,qz_1/z_2^2,qz_1z_2;q^3).
\end{align*}
In this procession, we have used the relations $$\tau(\Theta_{3}(y_3/y_1,y_3/y_2))=\Theta_{4}(z_1,z_2)~~\mbox{and}~~\tau(\Theta_{2}(y_3/y_1,y_3/y_2))=\Theta_{1}(z_1,z_2).$$ By comparing these two identities, we obtain \eqref{chenqi-new} and \eqref{chenqi-new2} quickly.
\qed

We remark that \eqref{chenqi-new} is in agreement with Schultz's cubic theta identity  \cite[Cor. 4.3]{schu}. The  reader is referred to S.H. Chan et al's latest paper \cite{liuaddnew} for new proofs and generalizations. 
Apart from the above result, we may derive more theta function identities from 
\eqref{generalcubic-pecular}. 
\begin{tl}
      \begin{align}
    \Theta_{3}^3(z_1,z_2)&-\Theta_{5}^3(z_1,z_2)= \Theta_{4}^3(z_1,z_2)-\Theta_{6}^3(z_1,z_2)\nonumber\\
    &=\frac{\poq{q}{\infty}^6}{(q^3;q^3)_{\infty}^3}\theta(q^2z_2/z_1^2,q^2z_1/z_2^2,q^2z_1z_2;q^3).\label{ppppppp-123}
    \end{align}
\end{tl}
\pf It only needs to specialize Theorem \ref{finaldl-new} with  $|Y_3|=-q^2$, i.e., $A(1)=0$. Substituting \eqref{3-3-A} into it yields
\begin{align*}
    \Theta_{3}^3(y_3/y_1,y_3/y_2)-\Theta_{5}^3(y_3/y_1,y_3/y_2)=\frac{\poq{q}{\infty}^6}{(q^3;q^3)_{\infty}^3}\theta(-y_1^3,-y_2^3,-y_3^3;q^3).
\end{align*}
We continue to use the replacements $\sigma$ and $\tau$ introduced above. 
In both cases, when $y_3^3=-q^2z_1z_2$, it is easy to check
\begin{align*}
\Theta_{3}^3(z_1,z_2)-\Theta_{5}^3(z_1,z_2)=\frac{\poq{q}{\infty}^6}{(q^3;q^3)_{\infty}^3}\theta(q^2z_2/z_1^2,q^2z_1/z_2^2,q^2z_1z_2;q^3)
    \intertext{and}
    \Theta_{4}^3(z_1,z_2)-\Theta_{6}^3(z_1,z_2)=\frac{\poq{q}{\infty}^6}{(q^3;q^3)_{\infty}^3}\theta(q^2z_2/z_1^2,q^2z_1/z_2^2,q^2z_1z_2;q^3),
\end{align*}
where we have also used  the relation $\tau(\Theta_{5}(y_3/y_1,y_3/y_2))=\Theta_{6}(z_1,z_2)$. On comparing these two identities, we obtain \eqref{ppppppp-123} at once.
\qed
\begin{tl}
     \begin{align}
        \Theta_{5}^3(z_1,z_2)&-\Theta_{2}^3(z_1,z_2)=
    \Theta_{6}^3(z_1,z_2)-\Theta_{1}^3(z_1,z_2)\\
    &=q\frac{\poq{q}{\infty}^6}{(q^3;q^3)_{\infty}^3}\theta(q^3z_2/z_1^2,q^3z_1/z_2^2,q^3z_1z_2;q^3).
     \end{align}
\end{tl}
\pf Assume that $y_1y_2y_3=-q^3$, then $A(0)=0$ in Theorem \ref{finaldl-new}, which in turn   gives rise to
\begin{align*}
    \Theta_{2}^3(y_3/y_1,y_3/y_2)-\Theta_{5}^3(y_3/y_1,y_3/y_2)=q\frac{\poq{q}{\infty}^6}{(q^3;q^3)_{\infty}^3}\theta(-y_1^3,-y_2^3,-y_3^3;q^3).
\end{align*}
We continue to use the two replacements $\sigma$ and $\tau$ introduced above. 
In both cases, we see that $y_3^3=-q^3z_1z_2$ and  easily check
\begin{align*}
\Theta_{2}^3(z_1,z_2)-\Theta_{5}^3(z_1,z_2)=q\frac{\poq{q}{\infty}^6}{(q^3;q^3)_{\infty}^3}\theta(q^3z_2/z_1^2,q^3z_1/z_2^2,q^3z_1z_2;q^3)
    \intertext{and}
    \Theta_{1}^3(z_1,z_2)-\Theta_{6}^3(z_1,z_2)=q\frac{\poq{q}{\infty}^6}{(q^3;q^3)_{\infty}^3}\theta(q^3z_2/z_1^2,q^3z_1/z_2^2,q^3z_1z_2;q^3).
\end{align*}
Comparing these two identities, we obtain the desired result.
\qed



Furthermore, other closed-form theta function identities can also be deduced from Corollary \ref{QQQ}. Here are two identities.
\begin{tl}Assume that $y_1y_2y_3=-q$ and $\omega=\exp(2\pi i/3)$. Then we have
   \begin{align}
\sum_{i=0}^{2}\bigg(\prod_{j=1}^3\theta(-y_j\omega^{i};q)\bigg)^3=&3\mathfrak{b}^3(q)\prod_{j=1}^3\theta(-y_j^3;q^3),
  \\
\sum_{i=0}^{2}\bigg(\prod_{j=1}^3\theta(-y_j\omega^{i};q)\bigg)^4
  =&3 \poq{q}{\infty}^4\Theta_{3}(y_3/y_1,y_3/y_2)\\
  &\times\big(\Theta_{3}^3(y_3/y_1,y_3/y_2)- 4\Theta_{2}^3(y_3/y_1,y_3/y_2)\big).\nonumber
   \end{align}
 \end{tl} 
\pf Performing as above,  we specialize \eqref{YYYYYY-new} with $m=3,4$ and the condition $y_1y_2y_3=-q$. It is easy to find that 
  \begin{align*}  
  a_0^3 + a_1^3 + a_2^3&=3 (A(0)^3+A(1)^3),\\ 
  a_0^4 + a_1^4 + a_2^4&=3 A(0)^4+ 12A(0)A(1)^3.
  \end{align*}
Recall that $a_0a_1a_2=A(0)^3+A(1)^3$ and the relation
 \begin{align*}\theta(-y_j,-y_j\omega,-y_j\omega^2;q)=\frac{\poq{q}{\infty}^3}{(q^3;q^3)_{\infty}}\theta(-y_j^3;q^3).
 \end{align*}
Then the result follows by a direct substitution of $A(0),A(1)$ and $a_i$ into the preceding identity.
            \qed

\subsubsection{ $\Delta(3)=4$: quadric theta identities}\label{3-4}
In this subsection, we shall consider the  case $n=3$ of Theorem \ref{a-A-dl-gen} specialized with $r_1=r_2=1,r_3=2$.
\begin{dl}With the same notation as in Theorem \ref{a-A-dl-gen}. 
  Let $\omega^2=-1$
  .  Then the following identities hold.
 \begin{align}
    A(0)^2+A(2)^2&=\frac{(q;q)_{\infty}^4}{2(q^2;q^2)_{\infty}^2}\bigg(\theta(y_1^2,y_2^2,y_1y_2q,y_1y_2q;q^2)\nonumber\\
      &+\theta(-y_1^2,-y_2^2,-y_1y_2q,-y_1y_2q;q^2)\bigg), 
      \label{PPPPPP-newnew0}\\
       A(0)^4+A(1)^4+A(2)^4&-2\left(A(0)A(2)-A(1)^2\right)^2\nonumber\\
       &=\frac{\poq{q}{\infty}^8\poqq{q^2}{\infty}^4}{(q^4;q^4)_\infty^4}\theta(y_1^4,y_2^4,q^2y_1^2y_2^2,q^2y_1^2y_2^2;q^4).
              \label{PPPPPP-newnew}
\end{align}
    where,  for arbitrary integers $ 0\leq s\leq 2$,
\begin{align}
A(s)
=q^{(s^2-s)/2}y_1^s\theta(q^{1+s}; q^{4})\theta(-y_2q^{1-s}/y_1;q^2)\theta(y_1^2y_2^2q^{1+s};q^4).
\label{tttt-inverse-newdef-newb}
\end{align}
\end{dl}
\pf Note that $y_1y_2y_3=-q$, i.e., $A(3)=0$. In this case we can reduce  \eqref{a-A-gen} to
 \begin{align}
\left\{
\begin{array}{rlll}
    a_0&=A(0)+A(1)&+A(2)\\
    a_1&=A(0)+\omega A(1)&-A(2)\\
    a_2&=A(0)- A(1)&+A(2)\\
    a_3&=A(0)-\omega A(1)&-A(2).
       \end{array}\right.\label{PPPPPP-newnewnew}
       \end{align}
          Based on this linear system, we easily find
         \begin{align}
         \left\{
\begin{array}{rlll}
       a_0+a_2=2A(0)+2A(2),&a_0-a_2=2A(1),\\
       a_1+a_3=2A(0)-2A(2),&a_1-a_3=2\omega A(1).
        \end{array}\right.\label{PPPPPP-newnewnew1}
      \end{align}
      From \eqref{PPPPPP-newnewnew1}, we may derive
       \begin{align*}
      &2A(0)^2+2A(2)^2=a_0a_2+a_1a_3\qquad\qquad\mbox{and}\\
       &A(0)^4+A(1)^4+A(2)^4-2\left(A(0)A(2)-A(1)^2\right)^2=a_0a_1a_2a_3.            
\end{align*}
After simplification via
\begin{align}
a_s&=\theta(-y_1\omega^{s},-y_2\omega^{s};q)\theta(-y_3\omega^{2s};q^{2})\nonumber\\
&=\theta(-y_1\omega^{s},-y_2\omega^{s};q)\theta(y_1y_2q\omega^{2s};q^{2}),\label{tttt-inverse-newdef-newa}    
\end{align} we get  \eqref{PPPPPP-newnew0} and \eqref{PPPPPP-newnew} correspondingly.
\qed


\begin{tl}Let $a_s$ and $A(s)$ be given by \eqref{tttt-inverse-newdef-newa} and \eqref{tttt-inverse-newdef-newb} respectively. Then it holds
\begin{align}
     &\theta^n(-y_1,-y_2;q)+\theta^n(y_1,y_2;q)\nonumber\\
     &\quad=n\sum_{0 \leqslant k \leqslant n / 2}(-1)^k\mathcal{C}_{n,k}\theta^k(y_1^2,y_2^2;q^2)\theta^{n-2k}(-y_1y_2,-y_1q/y_2;q^2)\label{chenqi1}
\end{align}
and
\begin{align}
     &\theta^n(-y_1,-y_2;q)+(-1)^n\theta^n(y_1,y_2;q)\nonumber\\
     &\quad=n\sum_{0 \leqslant k \leqslant n / 2}y_1^{n-2k}\mathcal{C}_{n,k}\theta^k(y_1^2,y_2^2;q^2)\theta^{n-2k}(\color{black}-y_1y_2q,-y_2/y_1;q^2).\label{chenqi111}
\end{align}
where
\[\mathcal{C}_{n,k}:=\frac{2^{n-2k}}{n-k}\binom{n-k}{k}\frac{(q;q)_{\infty}^{4k}}{(q^2;q^2)_{\infty}^{2k}}.\]
\end{tl}
\pf Recall that there is an binomial identity (cf. \cite[pp. 155--156, Exer. 1]{comtet})
\begin{align*}
   x^n+y^n&=\sum_{0 \leqslant k \leqslant n / 2}(-1)^k \frac{n}{n-k}\binom{n-k}{k}(x y)^k(x+y)^{n-2 k}
\end{align*}
and replaced $(x,y)$ with $(a_0,\pm a_2)$ and $(a_1,\pm a_3)$ in succession, obtaining
\begin{align*}
   a_s^n+(\pm 1)^n a_{s+2}^n&=\sum_{0 \leqslant k \leqslant n / 2}(-1)^k \frac{n}{n-k}\binom{n-k}{k}(\pm a_{s}a_{s+2})^k(a_{s}\pm a_{s+2})^{n-2 k},~~s=0,1.
\end{align*}
In the meantime, it is easy to compute
$a_s\pm a_{s+2}$ and $a_sa_{s+2}$ by \cite[P.42, Entry 29]{adithree}, i.e.,
\begin{align*}
   \theta(x,y;q)+\theta(-x,-y;q)&=2\theta(-xy;q^2)\theta(-xq/y;q^2),\\
   \theta(x,y;q)-\theta(-x,-y;q)&=\color{black}-2x\theta(-xyq;q^2)\theta(-y/x;q^2),
\end{align*}
and the basic relation $$\theta(x,y;q)\theta(-x,-y;q)=\frac{(q;q)_{\infty}^{4}}{(q^2;q^2)_{\infty}^{2}}\theta(x^2,y^2;q^2).$$
So we obtain {\color{black}\eqref{chenqi1}-\eqref{chenqi111}} by substituting these into the above identities and making some simplifications.
\qed

\subsection{Theta identities for the case $\Delta(4)=4$}\label{delta4}
For  convenience of writing,  we need to introduce the following vector notation and theta functions.
 \begin{dy}
\label{defnotas} For any integer vector $\mathbf{I}=(i_1,i_2,i_3)\in \mathbb{Z}^3$ and $\mathbf{Z}=(z_1,z_2,z_3)\in \mathbb{C}^3$, we write  $\mathbf{I}+s$ for $(i_1+s,i_2+s,i_3+s), s\in\{0,1/4,1/2\}$, and define
\begin{align}
S(\mathbf{I},\mathbf{Z})&:=q^{i_1^2+i_2^2+i_3^2+i_1i_2+i_1i_3+i_2i_3}z_1^{i_1}z_2^{i_2}z_3^{i_3}
\end{align}
as well as the corresponding theta series
\begin{subequations}
\begin{align}
\Theta_{1,s}(z_1,z_2,z_3)&:=\sum_{\mathbf{I}=-\infty}^{\infty }S(\mathbf{I}+s,\mathbf{Z}),
\label{theta-1s}\\
\Theta_{2,s}(z_1,z_2,z_3)&:=\sum_{\mathbf{I}=-\infty}^{\infty }(-1)^{i_2+s}\omega^{(i_1-i_3)}S(\mathbf{I}+s,\mathbf{Z}),\label{theta-2s}\\
\Theta_{3,s}(z_1,z_2,z_3)&:=\sum_{\mathbf{I}=-\infty}^{\infty }(-1)^{i_1-i_2}S(\mathbf{I}+s,\mathbf{Z}),\label{theta-3s}
\end{align}
\end{subequations}
where the notation $\sum_{\mathbf{I}=-\infty}^{\infty }$ stands for
$\sum_{i_1,i_2,i_3=-\infty}^{\infty }.$
\end{dy}
For convenience of writing, we first list the expressions of $A(i)$ in terms of $\Theta_{1,s}$ above. 
\begin{xinzhi}\label{ddd-ddd}For $\Delta(4)=4$,  
the following relations between $A(i)$ and $\Theta_{1,s}$ are valid.
\begin{align}\label{4-4-A-T}
\left\{\begin{array}{rl}
    A(0)&=\Theta_{1,0}(y_4/y_1,y_4/y_2,y_4/y_3)\theta(-|\textbf{Y}_4|;q^4),\\
    A(1)&=|Y_4|^{1/4}q^{-3/8}\Theta_{1,1/4}(y_4/y_1,y_4/y_2,y_4/y_3)\theta(-|\textbf{Y}_4|q;q^4),\\
    A(2)&=|Y_4|^{1/2}q^{-1/2}\Theta_{1,1/2}(y_4/y_1,y_4/y_2,y_4/y_3)\theta(-|\textbf{Y}_4|q^2;q^4),\\
    A(3)&=|Y_4|^{3/4}q^{-3/8}\Theta_{1,3/4}(y_4/y_1,y_4/y_2,y_4/y_3)\theta(-|\textbf{Y}_4|q^3;q^4).
    \end{array}\right.
\end{align}
\end{xinzhi}
\subsubsection{Miscellaneous theta identities}\label{4-1}
Given Corollary  \ref{a-A-dl}, we are able to find  more theta identities, as follows.
\begin{dl}\label{dl36}Let $\Theta_{1,s}$  denote $\Theta_{1,s}(y_4/y_1,y_4/y_2,y_4/y_3),$ $s\in\{0,1/4,1/2\}$. For any complex numbers  $y_1,y_2,y_3,y_4: y_1y_2y_3y_4=-q$ and $\omega=\exp(\pi i/2)$, the following theta identities hold:
     {\allowdisplaybreaks \begin{align*}
     &{\color{black}\prod_{j=1}^4\theta(-y_j;q)}=\big(\Theta_{1,0}+\omega\Theta_{1,1/2}\big)\theta
\big(q;q^{4}\big)+\omega^{1/2}q^{\color{black}-1/8}\Theta_{1,1/4}\theta
\big(q^2;q^{4}\big),
 \\
 &\frac{1}{2}\prod_{j=1}^4\theta(-y_j;q)+\frac{1}{2}\prod_{j=1}^4\theta(y_j;q)=\big(\Theta_{1,0}
+\omega\Theta_{1,1/2}\big)\theta\big(q;q^{4}\big),\nonumber\\
&\frac{1}{2}\prod_{j=1}^4\theta(y_j\omega^{-1};q)+\frac{1}{2}\prod_{j=1}^4\theta(y_j\omega;q)=\big(\Theta_{1,0}-\omega\Theta_{1,1/2}
\big)\theta\big(q;q^{4}\big),\nonumber\\
 &\frac{1}{2}\prod_{j=1}^4\theta(-y_j;q)-\frac{1}{2}\prod_{j=1}^4\theta(y_j;q)=\omega^{1/2}q^{\color{black}-1/8}\Theta_{1,1/4}\theta
\big(q^2;q^{4}\big),\nonumber
    \\
    & \frac{1}{2}\prod_{j=1}^4\theta(y_j\omega^{-1};q)-\frac{1}{2}\prod_{j=1}^4\theta(y_j\omega;q)=\omega^{3/2}q^{\color{black}-1/8}\Theta_{1,1/4}\theta
\big(q^2;q^{4}\big).
    \end{align*}}
\end{dl}
\pf It suffices to take in Corollary  \ref{a-A-dl} that $n=4$, $\omega=\exp(\pi i/2)=i$, and $y_1y_2y_3y_4=-q.$ Then  from \eqref{a-A}, 
we easily obtain
 \begin{align}
\left\{
\begin{array}{rllll}
    a_0&=A(0)+A(1)&+A(2)\\
    a_1&=A(0)+\omega A(1)&- A(2)\\
    a_2&=A(0)- A(1)&+ A(2)\\
    a_3&=A(0)-\omega A(1)&- A(2).
    \end{array}\right.\label{PPPPPP}
\end{align}
Utilizing the relations \eqref{PPPPPP}, it is easy to check that
\begin{align}\label{zzzzzz}\left\{\begin{array}{rl}
    a_0&=A(0)+A(1)+A(2),\\
a_0+a_2&=2A(0)+2A(2),\\
a_1+a_3&=2A(0)-2A(2),\\
a_0-a_2&=2A(1),\\
a_1-a_3&=2\omega A(1).
\end{array}\right.
\end{align}
Substituting all expressions of $a_i$ and $A(i)$ given by \eqref{4-4-A-T}  leads us to the corresponding theta identities as we wanted.
\qed

It is a bit of  surprise that $a_i$ and $A(i)$ given by \eqref{tttt-inverse-newdef-newa} and \eqref{tttt-inverse-newdef-newb} are also subject to the system of linear equation \eqref{PPPPPP}. Therefore, one may obtain the similar theta identities as those in Theorem \ref{dl36} but with different values.
\begin{tl}
Let $k_0=\theta(q^2;q^4)/\theta(q;q^4)$ and $\Theta_{1,s}$  denote $\Theta_{1,s}(y_4/y_1,y_4/y_2,y_4/y_3),$ $s\in\{0,1/4,1/2\}$. For
$\omega=\exp(\pi i/2)$ and $|\textbf{Y}_4|=-q$, there hold
\begin{align}
\prod_{j=1}^4\theta(y_j^2;q^2)+\prod_{j=1}^4\theta(-y_j^2;q^2)&=2\frac{(q^2;q^4)_{\infty}^2(q^4;q^4)_{\infty}^4}{(q;q)_{\infty}^6}(\Theta^2_{1,0}-\Theta^2_{1,1/2}),\label{417id}\\
\frac{\poq{q}{\infty}^{16}}{(q;q^2)_{\infty}^4(q^4;q^4)_{\infty}^8}\prod_{j=1}^4\theta(y_j^4;q^4)&=\Theta^4_{1,0}-q^{-1/2}k_0^4\Theta^4_{1,1/4}+\Theta^4_{1,1/2}\nonumber\\
&{\color{black}+2}\big(\Theta_{1,0}\Theta_{1,1/2}- q^{-1/4}k_0^2\Theta^2_{1,1/4}\big)^2.\label{418id}
\end{align}
       \end{tl}
    \pf Obviously, from  \eqref{PPPPPP} we have
    \begin{align}
    a_0a_2 &=(A(0)+A(2))^2-A(1)^2, \label{id326lemma315}\\
        a_1a_3 &=(A(0)-A(2))^2+A(1)^2.\label{id327lemma315}
    \end{align}
   Using with these two relations, one  may easily verify that
   \begin{align*}
       a_0a_2+a_1a_3&=2A(0)^2+2A(2)^2
       \end{align*}
  and
  \begin{align*}
       a_0a_1a_2a_3&=A(0)^4+A(1)^4+A(2)^4-2\left(A(0)A(2)-A(1)^2\right)^2
   \end{align*} are true. 
   
  Under the condition $|\textbf{Y}_4|=-q$, replacing each $A(i)~(i=0,1,2)$ above with the expression given by  \eqref{4-4-A-T}, and taking the relations among $a_i~(i=0,1,2)$, i.e.,
   \begin{align*}
       a_0a_2=\frac{(q;q)_{\infty}^8}{(q^2;q^2)_{\infty}^4}&\prod_{j=1}^4\theta(y_j^2;q^2),~~ a_1a_3=\frac{(q;q)_{\infty}^8}{(q^2;q^2)_{\infty}^4}\prod_{j=1}^4\theta(-y_j^2;q^2),\\
       \mbox{as well as}\qquad\qquad    & a_0a_1a_2a_3=\frac{(q;q)_{\infty}^{16}}{(q^4;q^4)_{\infty}^4}\prod_{j=1}^4\theta(y_j^4;q^4)
   \end{align*}
    into account,  we can obtain \eqref{417id} and \eqref{418id}.
    \qed
\subsubsection{Three-variable theta identities}\label{delta4-3}
Furthermore, by applying certain parameter transformations to \eqref{417id} and \eqref{418id}, respectively, we may obtain some interesting identities. For instance, by applying the following two parameter transformations 
\begin{align}
\sigma:(y_1,y_2,y_3,y_4)&\to(y_4/z_1,y_4/z_2,y_4/z_3,y_4),\label{4-4-sigma}\qquad\mbox{and}\\
\lambda:(y_1,y_2,y_3,y_4)&\to(y_4/z_1,y_4/z_2,-y_4/z_3,-y_4)\, (y_4^4=-qz_1z_2z_3)\label{4-4-lambda}
\end{align}
to \eqref{417id},  we are able to show a quadratic theta identity with three variables.
\begin{dl}
With the same notation as in Definition \ref{defnotas}. Write $\Theta_{n,s}$ for $\Theta_{n,s}(z_1,z_2,z_3),$ $1\leq n\leq 3, s\in\{0,1/4,1/2\}$. If $y_4^4=-qz_1z_2z_3$, then it holds
    \begin{align}
        \Theta_{1,0}^2-&\Theta_{1,1/2}^2=\Theta_{3,0}^2-\Theta_{3,1/2}^2\label{id314}\\
        &=\frac{\poq{q}{\infty}^6}{2\poqq{q^2}{\infty}^2(q^4;q^4)_{\infty}^2}\big(\theta\big(y_4^2/z_1^2,y_4^2/z_2^2,y_4^2/z_3^2,y_4^2;q^2\big)\nonumber\\
        &\qquad \qquad \qquad \qquad +
  \theta\big(-y_4^2/z_1^2,-y_4^2/z_2^2,-y_4^2/z_3^2,-y_4^2;q^2\big)\big).\nonumber
    \end{align}
   \end{dl}
\begin{proof}
 It suffices to apply $\sigma$ and $\tau$ to the left side of \eqref{417id}, respectively. The results are 
 \begin{align*}
     &\sigma\bigg(\prod_{j=1}^4\theta(y_j^2;q^2)+\prod_{j=1}^4\theta(-y_j^2;q^2)\bigg)\\
    = &\lambda\bigg(\prod_{j=1}^4\theta(y_j^2;q^2)+\prod_{j=1}^4\theta(-y_j^2;q^2)\bigg)\\
     =&\theta\big(y_4^2/z_1^2,y_4^2/z_2^2,y_4^2/z_3^2,y_4^2;q^2\big)+
  \theta\big(-y_4^2/z_1^2,-y_4^2/z_2^2,-y_4^2/z_3^2,-y_4^2;q^2\big).
 \end{align*}
On the other hand,  the right hand side of \eqref{417id} under the actions of $\sigma$ and $\tau$ satisfies 
 \begin{align}
     \sigma(\Theta_{1,0}^2(y_4/y_1,y_4/y_2,y_4/y_3)-\Theta_{1,1/2}^2(y_4/y_1,y_4/y_2,y_4/y_3))\nonumber\\=\lambda(\Theta_{1,0}^2(y_4/y_1,y_4/y_2,y_4/y_3)-\Theta_{1,1/2}^2(y_4/y_1,y_4/y_2,y_4/y_3)).\label{n=4relation2}
 \end{align}
At this stage, in view of the operators $\sigma$ and $\tau$, we easily check that for $s=0,1/2$
{\color{black}\begin{align}
    \sigma(\Theta_{1,s}(y_4/y_1,y_4/y_2,y_4/y_3))&=\Theta_{1,s}(z_1,z_2,z_3),\label{4-4-sigma}
\\
\intertext{and}
\lambda(\Theta_{1,s}(y_4/y_1,y_4/y_2,y_4/y_3))&=(-1)^{2s}\Theta_{3,s}(z_1,z_2,z_3).\label{4-4-lambda}
\end{align}}
Substituting all of these into \eqref{n=4relation2}, we obtain   the desired identity \eqref{id314}.
\end{proof}
In a very similar way, we turn to apply the replacements $\sigma$ above and 
\begin{align}
\tau:(y_1,y_2,y_3,y_4)&\to(y_4/z_1,\omega^3y_4/z_2,\omega^2y_4/z_3,\omega y_4)\label{4-4-tau}
\end{align}
 to \eqref{418id}, arriving at
\begin{dl}\label{quartic n=4}With the same notation as in Definition \ref{defnotas}. 
We have
    {\color{black}\begin{align}
    &\Theta_{1,0}^4-q^{-1/2}k_0^4\Theta_{1,1/4}^4+\Theta_{1,1/2}^4+2\left(\Theta_{1,0}\Theta_{1,1/2}-q^{-1/4}k_0^2\Theta_{1,1/4}^2\right)^2\nonumber\\ =&
\Theta_{2,0}^4-q^{-1/2}k_0^4\Theta_{2,1/4}^4+\Theta_{2,1/2}^4+2\left(\Theta_{2,0}\Theta_{2,1/2}-q^{-1/4}k_0^2\Theta_{2,1/4}^2\right)^2\label{newnewnew}\\
=&\frac{\poq{q}{\infty}^{16}}{(q;q^2)_{\infty}^4(q^4;q^4)_{\infty}^8}\theta(-qz_2z_3/z_1^3,-qz_1z_3/z_2^3,-qz_1z_2/z_3^3,-qz_1z_2z_3;q^4),\label{oldoldold}
    \end{align} }
    where  $k_0=\theta(q^2;q^4)/\theta(q;q^4).$
\end{dl}
\pf To show this theorem, we need to apply the replacements $\sigma$ and $\tau$ given by \eqref{4-4-sigma} and \eqref{4-4-tau} to \eqref{418id}. To be precise, under the action of $\sigma$,  we have 
\begin{align*}
     \sigma(\Theta_{1,s}(y_4/y_1,y_4/y_2,y_4/y_3))&=\Theta_{1,s}(z_1,z_2,z_3), \quad s=0,1/4,1/2.
\end{align*}
For the case $\tau$,  it is easy to check  that 
\begin{align*}
\tau(\Theta_{1,s}(y_4/y_1,y_4/y_2,y_4/y_3))&=\Theta_{2,s}(z_1,z_2,z_3), \quad s=0,1/4,1/2.
\end{align*} 
Under the condition $y_4^4=-qz_1z_2z_3$, substitution of these expressions into \eqref{418id} leads us to the desired identities.
\qed

    \begin{dl}Let $\Theta_{1,s}$ and $\Theta_{3,s}$ be given by \eqref{theta-1s} and \eqref{theta-3s} of Definition \ref{defnotas},   $k_0=\theta(q^2;q^4)/\theta(q;q^4).$ Then we have
{\color{black}\begin{align}
          (\Theta_{1,0}+\omega\Theta_{1,1/2})^2-(\Theta_{3,0}-\omega\Theta_{3,1/2})^2\label{quadrarid1}
         & = q^{-\frac{1}{4}}\omega k_0^2(\Theta_{1,1/4}^2+\Theta_{3,1/4}^2),\\
          2(\Theta_{1,0}\Theta_{1,1/2}+\Theta_{3,0}\Theta_{3,1/2})&=q^{-\frac{1}{4}}k_0^2(\Theta_{1,1/4}^2+\Theta_{3,1/4}^2).\label{quadrarid3}
       \end{align}}
    \end{dl}
\pf   For the cases $\sigma$ and $\lambda$, we can compute by the similar routine computation (details omitted here) that
{\color{black}
\begin{align}    
\sigma(A(i))&=\omega^{i/2}q^{i^2/8-i/4}\theta(q^{1+i};q^4)\Theta_{1,i/4}(z_1,z_2,z_3),\quad i=0,1,2,\label{4-4-sigma-A}\\
\lambda(A(i))&=(-1)^{i/2}\omega^{i/2}q^{i^2/8-i/4}\theta(q^{1+i};q^4)\Theta_{3,i/4}(z_1,z_2,z_3), \quad i=0,1,2.\label{4-4-lambda-A}
\end{align}
Due to
\begin{align*}
    \sigma(a_0a_2)&=\lambda(a_0a_2)\\
    &=\frac{(q;q)_{\infty}^8}{(q^2;q^2)_{\infty}^4}\theta(y_4^2/z_1^2,y_4^2/z_2^2,y_4^2/z_3^2,y_4^2;q^2), \quad y_4^4=-qz_1z_2z_3,
\end{align*}
we have
\begin{align*}
    \sigma((A(0)+A(2))^2-A(1)^2)=\lambda((A(0)+A(2))^2-A(1)^2).
\end{align*}
Substituting \eqref{4-4-sigma-A} and \eqref{4-4-lambda-A} into the above identity leads us to \eqref{quadrarid1}. 
 Next, we use  \eqref{id314}, i.e.,
    \begin{align*}
        \Theta_{1,0}^2-&\Theta_{1,1/2}^2=\Theta_{3,0}^2-\Theta_{3,1/2}^2
    \end{align*}
    to simplify \eqref{quadrarid1}, we obtain  \eqref{quadrarid3} at once.}
\qed

Other than that, it is of interest to see that  the last two relations in \eqref{zzzzzz} cover a novel quantic theta function identity.
\begin{tl} Let $\omega_0^4=-1$. Then it holds
\begin{align}
         \theta^4(-q\omega_0^3;q^4)-\theta^4(q\omega_0^3;q^4)&=\omega_0^2(\theta^4(-q\omega_0;q^4)-\theta^4(q\omega_0;q^4))\nonumber\\
&={\color{black}2q^{-1/2}\omega_0^3~\theta(q^8;q^{16})\Gamma_4(1)|_{q\to q^4}},\label{goodgoodgood}
    \end{align}
    where
\[\Gamma_4(1)|_{q\to q^4}=\sum_{i_1+i_2+i_3+i_4=1}q^{2(i_1^2+i_2^2+i_3^2+i_4^2)}.\]    
\end{tl}
\pf It is easy to check by virtue of the relations \eqref{zzzzzz} that 
$$a_1-a_3=\omega(a_0-a_2)=2\omega A(1).$$
Upon letting $y_1=y_2=y_3=y_4=\omega_0q^{1/4}, \omega_0^4=-1$, this reduces the last relation to
\begin{align*}
      \theta^4(-q^{\frac{1}{4}}\omega_0^3;q)-\theta^4(q^{\frac{1}{4}}\omega_0^3;q)&=\omega_0^2(\theta^4(-q^{\frac{1}{4}}\omega_0;q)-\theta^4(q^{\frac{1}{4}}\omega_0;q))\\&=2{\color{black}q^{-1/8}}\omega_0^3~\Gamma_4(1)\theta(q^2;q^4).
\end{align*}
Now a replacement of $q$ with $q^4$  leads us  to \eqref{goodgoodgood}.  
\qed

Besides these, we may establish a refined form of the theta identity \eqref{YYYYYY-new}.
\begin{dl} Let $a_i~(0\leq i\leq 3)$ and $A(i)~ (0\leq i\leq 2)$ be given by \eqref{PPPPPP}. Then
 \begin{align*} 
    a_0^{n}+a_1^n+a_2^n+a_3^n&=4\sum_{
        i_0,i_1,i_2\geq0
    }\binom{n}{i_0,4i_1,2i_2}A(0)^lA(1)^{4i_1}A(2)^{2i_2}\\
    &+4\sum_{i_0,i_1,i_2\geq0
    }\binom{n}{i_0,4i_1+2,2i_2+1}A(0)^lA(1)^{4i_1+2}A(2)^{2i_2+1}.
\end{align*}   
\end{dl}

\subsection{Theta identities for the case $\Delta(5)=5$}\label{delta5}
In this case, we can  specialize Corollary  \ref{a-A-dl} to the following results.
\begin{dl}\label{lastone}Assume that {\color{black}$\omega=\exp(2i\pi/5)$} and $y_1y_2y_3y_4y_5=-q$. Let's define
    \begin{align*}
a_i&:=\prod_{j=1}^5\theta(-y_j\omega^{i};q),\quad\,A(s):=q^{-s/2}\theta\big(-q^{s+1};q^{5}\big)\Gamma(s;y_1,y_2,y_3,y_4,y_5).\end{align*}
Then we have
\begin{align}\label{vvvvvvv}
&12\sum_{k=0}^3A(k)^5=G(a_0,a_1,a_2,a_3,a_4)+5G(A(0), A(1), A(2),A(3),0),\\
&12\sum_{k=0}^4a_k^5=5G(a_0,a_1,a_2,a_3,a_4)+5^4G(A(0), A(1), A(2),A(3),0),
\end{align}
where
\begin{align*}
     G(x, y, z,u,v)&:=2 x y^3 z + 3 x^2 y z^2 + 
 3 x^2 y^2 u + 2 x^3 z u + 
 2 y z^3 u \\
 &+3 y^2 z u^2 + 
 3 x z^2 u^2 + 2 x y u^3+ 
 2 x^3 y v + 3 y^2 z^2 v  \\&+ 
 2 x z^3 v + 2 y^3 u v + 
 12 x y z u v + 3 x^2 u^2 v + 
 2 z u^3 v \\& + 3 x y^2 v^2 + 
 3 x^2 z v^2 + 3 z^2 u v^2 + 
 3 y u^2 v^2 + 2 y z v^3 + 
 2 x u v^3.
\end{align*}
\end{dl}
\pf In view of Corollary \ref{QQQ}, we have 
\begin{align}
5^{m-1}\sum_{k=0}^3A(k)^m&=\sum_{S(m,5)}\binom{m}{i_0,i_1,i_2,i_3,i_{4}}a_0^{i_0}a_1^{i_1}a_2^{i_2}a_3^{i_3}a_{4}^{i_{4}},\label{dualform-000}
\\     \sum_{k=0}^4a_k^m&=5\sum_{S(m,5)}
                \binom{m}{i_0,i_1,i_2,i_3,0}A(0)^{i_0}A(1)^{i_1}A(2)^{i_2}A(3)^{i_3},
    \end{align}
where $S(n,5)$ is given by \eqref{defi}. Further simplification via {\sl Mathemtica} yields
\begin{align*}
5^{4}\sum_{k=0}^3A(k)^5&=5\sum_{k=0}^4a_k^5+50G(a_0,a_1,a_2,a_3,a_4),\\
\sum_{k=0}^4a_k^5&=5\sum_{k=0}^3A(k)^5+50 G(A(0), A(1), A(2),A(3),0),
\end{align*}
where the polynomial $G(x, y,z,u,v)$ is given as above. Based on these two expressions, we may solve out $\sum_{k=0}^4a_k^5$ and $\sum_{k=0}^3A(k)^5$ simultaneously. The proof is finished.
\qed

We conclude this section with two concrete identities for $m=2$ without going into  explicit theta expressions.
\begin{lz} Under the same notation with Theorem \ref{lastone}, we have
\begin{align*}
A(0)^2+A(1)^2+A(2)^2+A(3)^2&=a_0^{2}+2(a_1a_4+a_2a_3),\\
a_0^2+a_1^2+a_2^2+a_3^2+a_4^2&=5(A(0)^2+2A(2)A(3)).
\end{align*}
    \end{lz}

\section*{Acknowledgements}
This research was supported by the Natural Science Foundation of Zhejiang Province under
Grant No. LY24A010012 and the National Natural Science Foundation of
China under Grant No.  12471315.

\bibliographystyle{amsplain}

\end{document}